\documentclass[11pt,reqno]{amsart}
\usepackage[T1]{fontenc}
\usepackage{lmodern,amsmath,amssymb,mathtools,microtype,booktabs,tikz}
\usepackage[colorlinks=true,linkcolor=blue!45!black,citecolor=blue!45!black,urlcolor=blue!45!black]{hyperref}
\usetikzlibrary{arrows.meta}
\usepackage[margin=1.15in]{geometry}
\usepackage{xcolor}
\usepackage{graphicx}
\usepackage{pgfplots}
\usepgfplotslibrary{fillbetween}
\pgfplotsset{compat=1.18}
\newtheorem{theorem}{Theorem}

\theoremstyle{definition}

\theoremstyle{remark}

\newcommand{\R}{\mathbb R}
\newcommand{\Z}{\mathbb Z}
\newcommand{\Q}{\mathbb Q}
\newcommand{\C}{\mathbb C}
\newcommand{\SL}{\mathrm{SL}}\newcommand{\prim}{\mathrm{prim}}\newcommand{\Res}{\operatorname*{Res}}\newcommand{\rec}{\operatorname{rec}}\newcommand{\Laff}{L_{\mathrm{aff}}}\newcommand{\D}{\mathfrak F}\newcommand{\Cur}{\mathcal C}\newcommand{\eps}{\varepsilon}
\title[Boundary zeta functions of periodic convex curves]{Boundary zeta functions of periodic convex curves}
\author{Kevin Calderon}
\date{2026}
\address{Departamento de Matem\'aticas, Facultad de Ciencias, Universidad Nacional Aut\'onoma de M\'exico, 04510 Ciudad de M\'exico, Mexico}
\email{kevincalderon@ciencias.unam.mx}
\begin{document}
\begin{abstract}
The tropical zeta integral of a compact convex planar domain relates the geometry of its boundary to arithmetic sums over unimodular pairs. For an unbounded convex domain with a cyclic integral-affine symmetry, the integral diverges, but the branching times of the tropical wavefront can be counted over one period. For a positively curved $C^3$ boundary we obtain a decomposition into a universal Riemann zeta factor and an intrinsic curvature series, up to a holomorphic remainder in $\Re s>1/3$. We describe the higher-order Farey expansion underlying global continuation for smooth boundaries, together with the spectral uniformity needed to justify it, and a gluing construction along the caustic subdivision showing why its converse fails under that analytic input. Subtraction of the recession contribution gives an exact Mellin formula for the renormalized wavefront perimeter and a finite part of the swept area. For hyperbolas the curvature series is a partial Dedekind zeta; we discuss the candidate spectral pole profile and the arithmetic of the values at one and two. For parabolas the boundary series is exactly a scaled Mordell--Tornheim zeta divided by the Riemann zeta.
\end{abstract}
\maketitle

\section{Motivation}
One of the basic problems in the geometry of numbers is to understand the relation between a convex region in the plane and the integer lattice \cite{huxley1996,muller1999lattice} . A particularly familiar instance of the problem is to count the lattice points in a large circle, a question which goes back to Gauss. More generally, if $\Omega$ is a compact convex domain with nonempty interior, the leading term in the number of lattice points in $N\Omega$ is $N^2\operatorname{Area}(\Omega)$. It is in the error term that much of the geometry of the boundary enters. The circle problem is closely related to questions in analytic number theory \cite{hardy1915} . There is a curious feature of this problem. Rotating the plane generally changes the lattice, while an integral linear transformation of determinant one does not. Thus the Euclidean geometry of the boundary is not quite the geometry appropriate to the problem. For a smooth positively curved boundary there is a natural alternative to ordinary arc length, namely equiaffine length. If $z(t)$ parametrizes an arc $\gamma$, this length is
\[
 \Laff(\gamma)=\int |\det(z'(t),z''(t))|^{1/3}\,dt.
\]
It is independent of the parametrization and invariant under $\SL_2(\R)$; in particular it is invariant under $\SL_2(\Z)$ \cite{nomizu1994affine}. In Euclidean arc length coordinates it is $\int_\gamma K^{1/3}\,d\ell$, where $K$ is the Euclidean curvature. This quantity occurs naturally in estimates for lattice points on and near convex curves. We do not mean that it alone determines the lattice-point error. Rather, it gives a useful measure of the boundary geometry compatible with the lattice. The Riemann zeta function, $ \zeta(s)=1+2^{-s}+3^{-s}+4^{-s}+\cdots,$ organizes information about the positive integers into an analytic function. Something analogous can be done with a convex region. There are two rather different ways to proceed: one can use a function defined throughout the region, or one can form a series using the rational supporting lines of its boundary. In dimension two these two procedures turn out to be closely related. Earlier analytic approaches to convex lattice-point problems by Hlawka and Huxley \cite{hlawka1950,montoro2018hlawka}  also motivate the use of supporting data; a precise historical attribution for the particular antecedents of the present series would require additional references. The tropical construction used here is that of Kalinin, Lupercio and Shkolnikov \cite{KLS}. For a primitive lattice covector $u=(a,b)$, let $h_\Omega(u)=\min_{z\in\Omega}\langle u,z\rangle.$ The corresponding supporting half-plane is $\langle u,z\rangle\ge h_\Omega(u)$. Here and below primitive means that the coordinates have greatest common divisor one. Associate to each supporting line its nonnegative affine function on $\Omega$, and take the smallest of these functions:
\[
 \rho_\Omega(z)=\inf_{u\in\Z^2_{\prim}}(\langle u,z\rangle-h_\Omega(u)).
\]
This is a concave function, positive in the interior and zero on the boundary (with continuous extension). It is a distance in the integral-affine sense, not a metric distance between arbitrary pairs of points. Its level sets are particularly useful: if all the supporting lines are moved inward by raising their integral support heights by $t$, the remaining region is $\Omega_t=\{\rho_\Omega\ge t\}$. The corner locus of $\rho_\Omega$ is the tropical caustic. Its geometry keeps track of the changes which take place as the wavefront moves inward \cite{MS}.  One can now form the tropical zeta integral
\[
 Z_\Omega(s)=\int_\Omega\rho_\Omega(z)^{s-2}\,dA(z).
\]
The exponent has been chosen so that $Z_\Omega(2)=\operatorname{Area}(\Omega)$ and $Z_{r\Omega}(s)=r^s Z_\Omega(s)$ for $r>0$. Changing coordinates by an integral unimodular transformation permutes primitive covectors and preserves area, so $Z_\Omega$ is invariant. The same construction works in $\R^n$ with exponent $s-n$.Although the integral is easy to define, it is not so easy to calculate. There is a way to replace it by a series which makes much of its geometry visible. Let $m_\Omega=\max\rho_\Omega$ and let $M_\Omega$ be the locus where the maximum is attained. Keep just those primitive supporting directions which are active at at least one point of $M_\Omega$: $ E_\Omega=\{u:\exists z\in M_\Omega,\ \langle u,z\rangle-h_\Omega(u)=m_\Omega\}.$ The intersection of the corresponding half-planes is the minimal model
\[
 \widehat\Omega=\bigcap_{u\in E_\Omega}\{z:\langle u,z\rangle\ge h_\Omega(u)\}.
\]
There are only finitely many such directions: a compact neighborhood of the terminal locus lies in the interior and contains uniformly sized balls about its points, so an active normal has bounded Euclidean norm. The compact theory shows that the model is a rational-slope polygon, with the same terminal locus and terminal time, and with the same distance function near that locus \cite[\S3 and Appendix A]{KLS}. The useful thing about this polygon is not that every one of its corners is unimodular. In fact one must distinguish the corners at which the domain differs from the model from corners which remain unchanged. The planar minimal-model construction decomposes the part outside $\Omega$ into finitely many curvilinear triangles at unimodular corners. For the smooth positively curved situation the arc in each such triangle is strictly convex. A curvilinear triangle of this kind, bounded by an arc $\gamma$ and two rational-slope segments whose primitive directions form a lattice basis, will be called a $\gamma$-triangle. The triangles have disjoint interiors; they may share endpoints. To see how to recover $\gamma$ from its corner, choose integral-affine coordinates so that the two old supporting lines are the coordinate axes. Write $u,v$ for the two primitive inward normals, ordered so $\det(u,v)=1$. Insert the supporting line with normal $u+v$. The triangle removed by this operation has, in the coordinates
\[
 X=\langle u,z\rangle-h(u),\qquad Y=\langle v,z\rangle-h(v),
\]
the form $X,Y\ge0$, $X+Y\le T$, where
\begin{equation}\label{eq:T}
 T=T(u,v)=h(u+v)-h(u)-h(v).
\end{equation}
Consequently its area is $T^2/2$. The two new corners are again unimodular, and the operation can be repeated. This is the geometric origin of the Stern--Brocot tree. Every primitive ray between the two initial ones is obtained by mediants; equivalently the Euclidean algorithm reverses these insertions. The natural size of the cut is not its area but the square root of twice its area. It is also the time at which the three translated supporting lines concur. Thus, in a normalized $\gamma$-triangle, put
\[
 f_\gamma(a,b,c,d)=\sqrt{2S_{a,b,c,d}}=
 \gamma_{a+c,b+d}-\gamma_{a,b}-\gamma_{c,d}.
\]
The boundary zeta of the arc and of the whole compact boundary are
\begin{equation}\label{eq:compactF}
 F_\gamma(s)=\sum_{\substack{a,b,c,d\ge0\\ad-bc=1}} f_\gamma(a,b,c,d)^s,
 \qquad F_{\partial\Omega}(s)=\sum_\gamma F_\gamma(s).
\end{equation}
The zero coordinates in this sum are important: they include the initial cuts and the pairs having a coordinate ray as one endpoint. Zero-size cuts, if present, are omitted. Kalinin's work on Farey sums gives explicit identities for parabolic and circular arcs and related constructions \cite{Kalinin}; mechanical curves are another direction for this approach. The fundamental connection found by Kalinin, Lupercio and Shkolnikov is
\begin{equation}\label{eq:compact}
 s(s-1)Z_\Omega(s)=-F_{\partial\Omega}(s)+H_{\widehat\Omega}(s),
\end{equation}
initially for $\Re s>2$, where the last function is entire and depends just on the minimal model. More precisely it is $s(s-1)Z_{\widehat\Omega}(s)$, continued as an entire function. Each cut subtracts $T^s$ from this normalized integral. In particular, once the minimal model is known, the problem of understanding the analytic behavior of the integral reduces to understanding the small corner cuts. Here is one indication of how much information the boundary series contains. If $\gamma$ is $C^3$ with nowhere vanishing curvature, the residue formula of Kalinin, Lupercio and Shkolnikov \cite[Theorem 3.6]{KLS} gives a meromorphic continuation near $s=2/3$ and
\begin{equation}\label{eq:affres}
 \Res_{s=2/3}F_\gamma(s)=C_{\rm aff}\Laff(\gamma),\qquad
 C_{\rm aff}=\frac{\sqrt3\,\Gamma(1/3)^3}{2^{2/3}\pi^3}.
\end{equation}
Summing the arc formula, and using \eqref{eq:compact}, gives for a smooth positively curved compact domain
\[
 \Res_{s=2/3} Z_\Omega(s)=\frac92 C_{\rm aff}\Laff(\partial\Omega).
\]
An arithmetic series has recovered a quantity from real affine differential geometry. We will see that, for certain unbounded domains, a second residue carries rather different information.

\subsection*{What goes wrong at infinity.}
It is tempting to use the same integral for a closed unbounded convex domain $\Phi$. The appropriate convention is to take $h_\Phi(u)=\inf_{z\in\Phi}\langle u,z\rangle$ and omit covectors for which it is $-\infty$. Assume there is at least one nonzero finite primitive support (otherwise the distance as defined is infinite). Even under this assumption the integral cannot converge absolutely for $\Re s\ge1$. Indeed, an unbounded closed convex set has a nonzero recession direction $d$. One way to see this is to take a sequence going to infinity, normalize its direction from an interior point, and use convexity and closedness to pass to the limiting ray; the same argument from every point gives a common recession direction. Choose a small ball in the interior. Its translates along $d$ remain in the domain. A narrower half-strip inside this union has $\rho_\Phi\ge r>0$, because each point is the center of an interior ball of radius $r$ and all nonzero integral normals have norm at least one. On the same strip, a single finite support bounds $\rho_\Phi$ above by $C(1+t)$, with $t$ distance along the strip. For $\sigma=\Re s\ge2$ the integrand in absolute value is bounded below by $r^{\sigma-2}$. For $1\le\sigma<2$ it is bounded below by $C^{\sigma-2}(1+t)^{\sigma-2}$, whose integral diverges. This is the obstruction: the distance cannot get small along the strip, nor can it grow faster than linearly. This argument does not assert divergence for every $s$ for every unbounded domain; in the periodic situation we will have a stronger obstruction. Could we instead use a minimal model? The definition using a finite attained maximum has a limited extension to unbounded domains. A parabola already shows what can fail. The region on the convex side of any nondegenerate parabola contains Euclidean balls of arbitrarily large radius. For $y\ge ax^2$, for example, a ball of radius $R$ centered at $(0,aR^2+R)$ is contained in the region. A ball of radius $R$ contained in a domain forces its center to have tropical distance at least $R$, since each primitive normal has norm at least one. The conclusion persists under invertible affine maps, since their least singular value is positive. Thus $m_\Phi=+\infty$ for a parabola and it has no terminal minimal model in the preceding sense. The same obstruction occurs for domains with a full-dimensional recession cone, including the hyperbolic regions considered below. A cone at infinity can still be useful as a reference model; it is not a terminal minimal model. There is a further difficulty, but it is not a general nonintersection theorem. For example, consider the half-strip $[0,\infty)\times[0,1]$. Its tropical distance is $\min(x,y,1-y)$, with maximum $1/2$ and terminal locus $[1/2,\infty)\times\{1/2\}$. The three displayed normals are active there, and its minimal model is the half-strip itself. Thus the assertion that an unbounded domain with a minimal model must have disjoint model and domain boundaries is false. Nor does the existence of a model automatically furnish a finite, useful family of curved arcs. We need a different device for the examples of interest here.

\section{Boundary zeta functions for domains with symmetries}
There is a fairly natural class of unbounded regions for which the problem at infinity can be turned into a problem on a compact interval. Suppose an unbounded convex domain repeats itself under an integral linear transformation. The transformation need not be a translation; the simplest example is a branch of a hyperbola, which in suitable real coordinates is invariant under a stretch in one coordinate and a contraction in the other. A parabola repeats itself under a shear combined with a translation. In both cases the curve has a compact piece which determines the rest of the curve. We shall consider a closed convex domain $\Omega$ with nonempty interior, nonzero recession cone $C=\rec(\Omega)$ and nonempty open inward dual cone $U=\operatorname{int}C^\vee$, where $ C^\vee=\{u:\langle u,d\rangle\ge0\text{ for every }d\in C\}.$ Suppose $M(z)=Az+c$ preserves $\Omega$, where $A\in\SL_2(\Z)$ and $c\in\R^2$. Write $\Gamma=\langle M\rangle$ and $B=A^{-T}$. The action of $B$ on the interval of inward rays $U/\R_{>0}$ is required to be free, properly discontinuous and cocompact. The linear case is $c=0$. These conditions are stronger than mere invariance under an infinite-order matrix. We use real translations in the affine case because the choice of origin ought not to affect the boundary series. Assume for the moment that the boundary is $C^2$ with strictly positive curvature. For $u\in U$ the lower support is finite and attained. If a minimizing sequence escaped to infinity, a limiting direction would be a recession direction with nonpositive pairing with $u$, contradicting $u\in U$. Strict convexity gives a unique contact point. The normal correspondence between the boundary and the ray interval is locally a diffeomorphism. In the periodic situations considered here it covers the whole boundary: a contact normal at a finite boundary point cannot be on the edge of $C^\vee$, for a recession ray would then lie in the supporting line. Thus a fundamental interval of rays corresponds to a fundamental arc of the boundary.

There is an especially simple reason that the old integral fails in this setting. The distance is invariant under $M$ since
\begin{equation}\label{eq:supportcov}
 h(Bu)=h(u)+\langle Bu,c\rangle.
\end{equation}
Choose a small positive-area set with disjoint translates in a fundamental sector (or strip); its translates all contribute the same positive amount to the absolute integral for any $s$. For a hyperbolic period this sector is taken around the affine fixed point; for a shear period the fundamental strip is transverse to its nonzero translation. Equivalently, one can choose a small tube about a compact subarc in the interior with disjoint translates. Consequently the full integral has no half-plane of absolute convergence. Instead of integrating over the entire domain, let us count the cuts made in one period of the boundary.

\subsection*{A period and its tropical caustic.}
\begin{figure}[ht]
\centering\begin{tikzpicture}[x=.39cm,y=.39cm,>=Stealth,
  every node/.style={font=\small},
  curve/.style={black,line width=.85pt},
  tangent/.style={black,line width=.65pt},
  caustic/.style={blue!65!black,densely dashed,line width=.8pt,-{Stealth[length=2mm]}},
  point/.style={circle,fill=black,inner sep=1.25pt},
  declare function={X(\t)=(1+8*\t)/sqrt(1+16*\t*(1-\t));
                    Y(\t)=(9-8*\t)/sqrt(1+16*\t*(1-\t));}]
\foreach \s in {0,11,22}{
  \begin{scope}[shift={(\s,0)}]
    \coordinate (p0) at (1,9);
    \coordinate (p1) at (1.5,3.5);
    \coordinate (p2) at (3.5,1.5);
    \coordinate (p3) at (9,1);
    \coordinate (v)  at (1,1);
    \coordinate (v0) at (1,5);
    \coordinate (v1) at (2,2);
    \coordinate (v2) at (5,1);
    \begin{scope}
      \clip (.25,.25) rectangle (10,10);
      \fill[gray!9] plot[domain=-.035:1.035,samples=180,variable=\t]
        ({X(\t)},{Y(\t)}) -- (15,15) -- cycle;
      \ifnum\s=11
        \fill[blue!10] (v) -- (p0) --
          plot[domain=0:1,samples=150,variable=\t] ({X(\t)},{Y(\t)}) -- cycle;
      \fi
      \ifnum\s=22
        \fill[blue!13] (v0) -- (p0) --
          plot[domain=0:.25,samples=70,variable=\t] ({X(\t)},{Y(\t)}) -- cycle;
        \fill[blue!13] (v1) -- (p1) --
          plot[domain=.25:.75,samples=70,variable=\t] ({X(\t)},{Y(\t)}) -- cycle;
        \fill[blue!13] (v2) -- (p2) --
          plot[domain=.75:1,samples=70,variable=\t] ({X(\t)},{Y(\t)}) -- cycle;
        \fill[gray!45] (v)--(v0)--(v1)--(v2)--cycle;
      \fi
      \draw[gray!65,line width=.55pt] plot[domain=-.035:1.035,samples=160,variable=\t]
         ({X(\t)},{Y(\t)});
      \draw[curve] plot[domain=0:1,samples=150,variable=\t] ({X(\t)},{Y(\t)});
    \end{scope}
    \ifnum\s=0
      \node at (6.2,7.6) {$\Omega$};
      \node[anchor=west] at (2.4,4.8) {$\gamma_p$};
      \draw[thin] (2.35,4.65)--({X(.15)},{Y(.15)});
      \node at (5.1,-.45) {(a) One period};
    \fi
    \ifnum\s=11
      \draw[tangent] (p0)--(v)--(p3);
      \draw[caustic] (v)--(2.72,9.6);
      \draw[caustic] (v)--(7.7,7.7);
      \draw[caustic] (v)--(9.6,2.72);
      \node[blue!65!black] at (5.5,8.8) {$K_\Sigma$};
      \node[blue!65!black,font=\scriptsize] at (2.95,8.25) {$1$};
      \node[blue!65!black,font=\scriptsize] at (6.65,7.25) {$1$};
      \node[blue!65!black,font=\scriptsize] at (8.35,3.05) {$1$};
      \node at (1.56,1.77) {$\Gamma$};
      \node[point,label=below left:$v$] at (v) {};
      \node at (5.1,-.45) {(b) The three caustic rays};
    \fi
    \ifnum\s=22
      \draw[tangent] (p0)--(v)--(p3);
      \draw[tangent] (v0)--(v1)--(v2);
      \foreach \P in {v0,v1,v2}{\node[point] at (\P) {};}
      \node[point,label=below left:$v$] at (v) {};
      \node[point,label=above right:$p_1$] at (p1) {};
      \node[point,label=above right:$p_2$] at (p2) {};
      \node[blue!65!black] (g1) at (3.0,6.6) {$\gamma_1$};
      \draw[blue!65!black,thin] (g1.west)--({X(.07)},{Y(.07)});
      \node[blue!65!black] (g2) at (4.25,4.15) {$\gamma_2$};
      \draw[blue!65!black,thin] (g2.south west)--({X(.5)},{Y(.5)});
      \node[blue!65!black] (g3) at (6.7,3.1) {$\gamma_3$};
      \draw[blue!65!black,thin] (g3.south)--({X(.93)},{Y(.93)});
      \node at (5.1,-.45) {(c) Unimodular pieces};
    \fi
    \node[point,label=above right:$p$] at (p0) {};
    \node[point,label=above right:$Mp$] at (p3) {};
  \end{scope}
}
\end{tikzpicture}
\caption{A fundamental arc of a periodic hyperbola,
    its rational tangent cone with three caustic rays,
    and the subdivision into unimodular
    $\gamma$-triangles. The gray quadrilateral is
    removed in the preliminary resolution.}
\label{fig:period}
\end{figure}
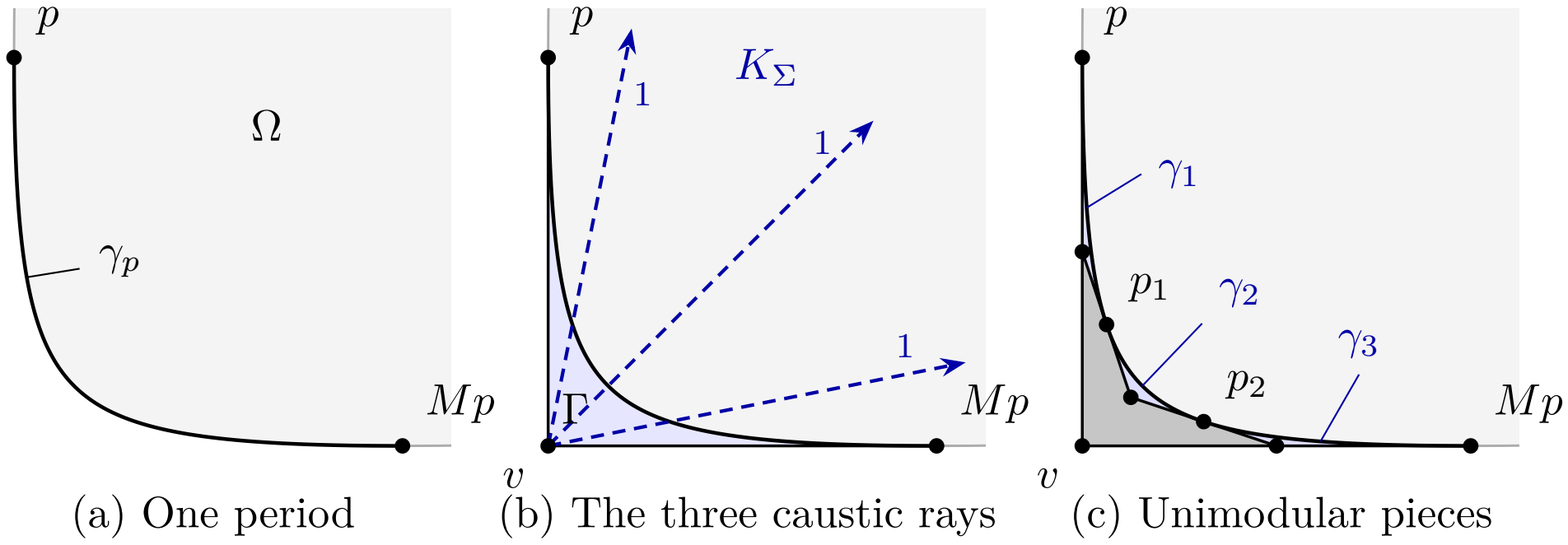

Choose a point $p$ of the boundary with rational tangent and follow the curve to $Mp$. Let $\gamma_p$ be this arc. The two supporting lines meet at a point $v$, and the arc together with the two segments from $v$ encloses a curvilinear triangle. In general its two straight sides do not form a lattice basis, so that the Farey construction of \S1 cannot yet be applied. We will refer to this larger region as a $\Gamma$-triangle, reserving the term $\gamma$-triangle for the unimodular pieces. There is a natural way to resolve the corner, using the tropical geometry of a cone. Let $\Sigma$ be the rational cone at $v$ cut out by the two inward half-planes. Move $v$ to the origin. Its tropical distance is the minimum of the linear functions $\langle u,z\rangle$ for primitive integral $u\in\Sigma^\vee$. Its caustic consists of the rays on which more than one such function attains the minimum. The conormals participating in these minima, ordered between the two original conormals, give a finite unimodular subdivision of $\Sigma^\vee$. One must retain all primitive conormals occurring in a minimum, including the intermediate lattice points when a caustic ray has weight greater than one. This is the dual description of the caustic of a rational angle in Mikhalkin and Shkolnikov \cite[Proposition 11.1 and Corollary 11.2]{MS}. Consecutive conormals are a lattice basis: the segment between them lies on the supporting line of the active lattice points, and the triangle they form with the origin contains no other lattice points. Pick's theorem gives determinant one. For each of these conormals draw the corresponding tangent to $\gamma_p$. The new tangents cut off a polygon at the old corner and leave smaller curvilinear triangles, now at unimodular corners. These are the $\gamma_i$-triangles to which the ordinary boundary zeta applies. Figure~\ref{fig:period} illustrates this construction. The rays of the primal caustic are not themselves new tangent lines: they determine the conormals used to draw them.

There is a small point about the choice of the first tangent. We want the resolution to repeat with the domain, without losing a Farey pair at the seam of a period. For a pointed recession cone $C$, take the ordered sequence $(w_i)_{i\in\Z}$ of primitive inward conormals whose linear functions attain the tropical distance somewhere in the interior of $C$ (including all the conormals at each weighted caustic ray). The caustic is invariant under the period map; its active conormals form a locally finite sequence on the interval of inward rays, with $\det(w_i,w_{i+1})=1$ and, after replacing the generator by its inverse if necessary, $Bw_i=w_{i+\ell}$ for some $\ell\ge1$. Local finiteness follows by bounding the norms of active conormals on compact subcones of the primal cone, or by the continued-fraction description of the caustic \cite[\S11]{MS}. The analogous sequence in the case of a recession ray is obtained by taking the primitive conormals of smallest positive value on that ray: in shear coordinates $U=\{(a,b):b>0\}$ it is $(a,1)$, $a\in\Z$. The finite subdivision of a rational corner between any two of these successive-period conormals agrees with the corresponding portion of this sequence. Thus choose $p$ to have conormal $w_0$, and subdivide the corner between $p$ and $Mp$ by its tropical caustic. This gives precisely the arcs $\gamma_i$, $0\le i<\ell$, between consecutive conormals $w_i,w_{i+1}$.The boundary zeta of the periodic domain is now defined simply by adding the usual boundary zetas:
\begin{equation}\label{eq:periodic}
 \D_{\Omega,\Gamma}(s)=\sum_{i=0}^{\ell-1}F_{\gamma_i}(s).
\end{equation}
The reason for the preceding choice can be understood directly from the tropical distance of the recession cone. If a unimodular pair $u,v$ straddled an active conormal $w_i$, then $w_i=au+bv$ with positive integers $a,b$. At an interior point of the cone where $w_i$ is active, both $u$ and $v$ have value at least the same positive minimum, a contradiction. For a recession ray the same argument uses the smallest positive value on the ray. Therefore no Farey pair crosses a subdivision conormal. Each pair is in exactly one of the unimodular sectors, and the usual Farey construction enumerates all pairs in that sector, including its initial pair.Consequently an equivalent, useful computational expression is
\[
 \D_{\Omega,\Gamma}(s)=\sum_{[u,v]}\bigl(h(u+v)-h(u)-h(v)\bigr)^s,
\]
where $[u,v]$ denotes an orbit of unordered unimodular pairs in $U$ under $B$. The affine term in \eqref{eq:supportcov} cancels, and strict curvature makes each branching time positive. This explains why the sum of ordinary boundary zetas is independent of which caustic conormal starts the period. An arbitrary rational starting tangent can omit pairs crossing the extra subdivision rays, so its uncorrected sum is not in general the same function. Replacing $M$ by $M^m$, $m\ge1$, multiplies the series by $m$. All powers use the real logarithm of the positive branching time.

\subsection*{Curvature at rational tangents.}
A large number of the terms in \eqref{eq:periodic} come from two almost parallel supporting lines. To understand such terms, one should look at the behavior of the boundary near one contact point. Let $\gamma_p^*$ be the fundamental arc with its final endpoint omitted, and let $\gamma_{p,\Q}^*$ consist of its points with rational tangent. For $q$ in this set, write $u_q$ for the primitive inward integral normal and $K(q)$ for the ordinary Euclidean curvature. Define the periodic curvature series by
\begin{equation}\label{eq:curvature}
 \Cur_{\Omega,\Gamma}(s)=\sum_{q\in\gamma_{p,\Q}^*}
 \left(\frac{1}{2K(q)\|u_q\|^3}\right)^s.
\end{equation}
Although neither Euclidean curvature nor the norm of a normal is individually invariant under $\SL_2(\Z)$, their combination in this formula is invariant. In fact if $e$ is a unit tangent at $q$, an area-preserving linear map changes curvature by the factor $\|Ae\|^{-3}$ and the normal norm by the factor $\|A^{-T}u_q\|/\|u_q\|=\|Ae\|$. The two changes cancel. Hence \eqref{eq:curvature} is independent of the starting point, including starting points not in the caustic conormal sequence.There is a second description, more convenient for calculations. Extend $h$ homogeneously to $U$ and put
\[
 \kappa(u)=-\tfrac12 D^2h(u)[w,w],\qquad \det(u,w)=1.
\]
Euler's identity for the homogeneous support function implies $D^2h(u)[u,z]=0$, so the answer is unchanged by replacing $w$ by $w+tu$. The differential of the normal-to-contact correspondence has transverse eigenvalue $-1/(K\|u\|)$, by the radius of curvature formula for a lower support. The transverse component of $w$ has length $1/\|u\|$. It follows that $\kappa(u)=1/(2K\|u\|^3)$. This argument also gives positivity, and the affine support identity proves invariance under $B$. For a $C^r$ positively curved boundary with $r\ge2$, the support is $C^r$ on $U$: in a graph chart the derivative of the graph has a nondegenerate $C^{r-1}$ inverse, and integration gives the support of class $C^r$. In particular,
\[
 \Cur_{\Omega,\Gamma}(s)=\sum_{[u]\,\prim}\kappa(u)^s,
 \qquad \kappa(tu)=t^{-3}\kappa(u)\quad(t>0).
\]

\subsection*{The first singularities.}
The first result shows that the curvature series controls two distinguished singularities of the boundary series. Set
\[
 C_0=\mathrm B(1/3,1/3)-2\zeta(4/3),
\]
where $\mathrm B$ denotes the beta function.
\begin{theorem}[Universal decomposition]\label{thm:one}
Suppose $(\Omega,\Gamma)$ satisfies the periodicity assumptions above and the boundary is $C^3$ with strictly positive curvature. The boundary series converges absolutely exactly for $\Re s>2/3$ and extends meromorphically to $\Re s>1/3$. There it has the representation
\begin{equation}\label{eq:main}
 \D_{\Omega,\Gamma}(s)=[2\zeta(2s)+C_0]\Cur_{\Omega,\Gamma}(s)+H_{\Omega,\Gamma}(s),
\end{equation}
where $H_{\Omega,\Gamma}$ is holomorphic. The curvature series is interpreted by continuation. The only possible poles in this half-plane are simple, at $2/3$ and $1/2$, with residues
\begin{equation}\label{eq:res}
 r_\Omega=C_{\rm aff}\Laff(\partial\Omega/\Gamma),\qquad b_\Omega=\Cur_{\Omega,\Gamma}(1/2).
\end{equation}
The first pole is genuine; the second is removable exactly when $b_\Omega=0$.
\end{theorem}

The reason for the exponent $2/3$ is quite geometric. Write $h(a,b)=bf(a/b)$ in a unimodular chart and $k=-f''/2$. If $a/b,c/d$ are Farey neighbors, the Hata interpolation identity expresses the cut in terms of a point $\xi_I$ between them:
\begin{equation}\label{eq:hata}
 T_I=-\frac{1}{b+d}\int_I S_I(x)f''(x)\,dx
     =\frac{k(\xi_I)}{bd(b+d)}.
\end{equation}
Here $S_I$ is the tent function which is one at the mediant and zero at the ends. There are on the order of $N^2$ primitive normals of size at most $N$, while a cut whose two denominators are of size $N$ has size of order $N^{-3}$. The curvature factor in this calculation is exactly the coefficient in $\Cur_{\Omega,\Gamma}$, whose residue gives equiaffine length. There is another way for a cut to be small: one normal is fixed and the other travels out along a Farey branch. The times then decrease quadratically, accounting for the factor $2\zeta(2s)$ and the possible pole at $1/2$. The congruence $d\equiv\pm\bar a\pmod b$ relates the remaining sum to the distribution of modular inverses; a smoothed discrepancy estimate \cite{BRS} gives the holomorphic error on $\Re s>1/3$. The details of the proof are to appear in the companion \cite{Companion}.

\subsection*{How far can one continue?}
The first theorem uses only the leading curvature term. If the curve is smoother, one can retain more terms of the interpolation formula. This leads to the following continuation statement, with the analytic input made explicit.
\begin{theorem}[Global continuation, conditional on uniform spectral continuation]\label{thm:two}
Under the assumptions of Theorem \ref{thm:one}, suppose $\partial\Omega$ is $C^\infty$. If smooth modular-inverse sums admit meromorphic continuation with locally uniform distributional bounds (as specified below), then $\D_{\Omega,\Gamma}$, $\Cur_{\Omega,\Gamma}$ and $H_{\Omega,\Gamma}$ extend meromorphically to $\C$.
\end{theorem}
The geometric idea is to expand the curvature in \eqref{eq:hata} about one end of the Farey interval. Each additional derivative improves the decay in the denominators; after a sufficiently long expansion the remaining sum converges in any prescribed half-plane $\Re s>-R$, where $R>0$. The coefficients involve Hurwitz zeta functions from the progressions $d\equiv\pm\bar a\pmod b$, and sums over modular inverses of smooth weights. Scalar Selberg--Kloosterman zeta continuation must be uniform enough in the two Fourier frequencies to permit summation: on each compact spectral parameter set $L$, one needs a common pole-clearing polynomial $p_L$ and bounds $|p_L(w)K_{m,n}(w)|\ll_L(1+|m|+|n|)^{A_L}$, where $K_{m,n}(w)=\sum_{b\ge1}b^{-w}\sum_{a\bmod b}^{*}e^{2\pi i(ma+n\bar a)/b}$. This is the analytic input, not a consequence of smoothness. The proposed proof and verification of that input are reserved for \cite{Companion}; the curvature series alone continues by ordinary Euler--Maclaurin summation. Once this input is established, arbitrary-order interpolation gives the continuation of the boundary series, and \eqref{eq:main} gives that of $H$.

\section{The regularized zeta function}
There is a geometric way of recovering the boundary series which has little to do with its analytic continuation. To explain it, let us return to the wavefront picture. For a compact region the wavefront eventually dies out. For the periodic regions of \S2 there is no terminal time: the front moves indefinitely, and after the last branching time it has a particularly simple shape. The recession cone supplies a reference wavefront against which this shape can be measured. Put $\Omega_t=\bigcap_{u\in U\cap\Z^2_{\prim}}\{z:\langle u,z\rangle\ge h(u)+t\}$. We use lattice perimeter $L_\Omega(t)$ per period: a segment with primitive inward normal $u$ contributes its Euclidean length divided by $\|u\|$. This convention arises naturally from the motion, since the Euclidean normal speed of the corresponding line is $1/\|u\|$. In the pointed case the recession wavefront is defined by the same inequalities with all support heights zero. In the half-plane dual case the simultaneous inequalities for all normals $(a,b)$ force the primal horizontal coordinate to be zero and the vertical coordinate to be at least $t$ in suitable coordinates: the resulting ray has zero two-dimensional perimeter contribution in the periodic caustic formula. We use that convention rather than a Euclidean length on a ray.

Keep the periodic caustic conormals $w_i$ of \S2. There are integers $c_i\ge2$ with $w_{i-1}+w_{i+1}=c_i w_i$. Consecutive determinants show that $c_i$ is an integer; the active-conormal condition gives the inequality. In the pointed case at least one $c_i>2$ in a period, since otherwise all successive differences are equal, giving rational ends. In the shear case every $c_i=2$. Put $h_i=h(w_i)$ and define
\begin{equation}\label{eq:K}
 K_C=\sum_{i\bmod\ell}(c_i-2),\qquad P_0=\sum_{i\bmod\ell}(c_i h_i-h_{i-1}-h_{i+1}).
\end{equation}
The second expression is invariant under the affine period even if individual heights are not: the added linear terms cancel in the recurrence. In the linear case it is just $\sum_i(c_i-2)h_i$. To see why these quantities occur, solve the equations of the two adjacent intersections on the supporting line of $w_i$. Its lattice length at time $t$ is $c_i(h_i+t)-(h_{i-1}+t)-(h_{i+1}+t)$. It is nonnegative by concavity and $c_i\ge2$. Thus the caustic tangent polygon has lattice perimeter $K_Ct+P_0$ per period. The first term depends only on the recession cone.

Now insert a mediant normal between $u,v$. In the translated coordinates $X=\langle u,z\rangle-h(u)-t$, $Y=\langle v,z\rangle-h(v)-t$, the new constraint is $X+Y\ge T(u,v)-t$. For $T>t$ a triangle of lattice leg $T-t$ is removed, decreasing the perimeter by $T-t$: two pieces of length $T-t$ disappear and one of the same lattice length is inserted. For $T\le t$ the inequality is redundant. Moreover the branching times strictly decrease along a Farey branch, since strict concavity of $h(v+ru)$ implies
\[
 h(v+2u)-h(v+u)<h(v+u)-h(v).
\]
Consequently at fixed positive $t$ the active cuts form a finite forest, by convergence of the sum at $s=1$. They really can be performed in tree order: in a refined fan, the edge coefficient of a newly inserted normal is one, and coefficients of its two neighbors increase by one. A normal with coefficient one has its parents as neighbors, and its current edge length is its insertion time minus $t$; normals with coefficient at least two have nonnegative lengths by support superadditivity. This verifies that no unintended intersection invalidates the corner construction. If a root or a descendant has time at most $t$, adding the parent inequalities makes its mediant redundant, and the same holds down its branch. Hence
\[
 L_\Omega(t)=K_Ct+P_0-\sum_{[u,v]}(T(u,v)-t)_+.
\]
At $t=0$ the limiting tangent polygon has lattice perimeter zero, although its Euclidean arc length need not be zero. To verify this, refine every root to depth $n$. The Euclidean lengths of the resulting convex polygonal arcs in a period are bounded uniformly (each lies in a fixed compact cap between its two root tangents). The sum of the lattice lengths of edges with normal norm greater than $R$ is at most that bound divided by $R$. Every one of the finitely many normals of norm at most $R$ has edge length tending to zero, since both adjacent normals approach it and its contact point is unique. First take $n\to\infty$, then $R\to\infty$. It follows that $P_0=\sum T=\D_{\Omega,\Gamma}(1)$. We arrive at the particularly simple formula
\begin{equation}\label{eq:perim}
 L_\Omega^{\rm ren}(t):=L_\Omega(t)-K_Ct
 =\sum_{[u,v]}\min(t,T(u,v)).
\end{equation}
The shape of this function conveys the entire branching spectrum: it is increasing and concave, locally piecewise linear for $t>0$, and the slope away from a branching time counts the times larger than $t$. After the largest time $T_{\max}$, which exists because there are finitely many roots and times decrease along branches, it is the constant $\D(1)$. The area interpretation is perhaps the most satisfactory reason for considering this subtraction. Let $A_\Omega(R)$ be the area swept out from time zero to time $R$ in the quotient by the period. The coarea formula gives $A_\Omega'(t)=L_\Omega(t)$, since the normal speed of each edge converts Euclidean length into lattice length. In the hyperbolic case the quotient is represented by a fixed radial fundamental sector centered at the affine fixed point; in the shear case by a strip transverse to the translation. These sets are identified on their period sides by an area-preserving map. One gets from \eqref{eq:perim}
\begin{equation}\label{eq:area}
 A_\Omega(R)=\frac{K_C}{2}R^2+\D(1)R-\frac12\D(2)
 +\frac12\sum_{[u,v]}(T(u,v)-R)_+^2.
\end{equation}
This follows simply by integrating $\min(t,T)$, whose integral from zero to $R$ is $TR-T^2/2+(T-R)_+^2/2$. The final term disappears entirely for $R\ge T_{\max}$. In particular the finite part after subtracting the quadratic and linear terms is $-\D(2)/2$. At time zero the elementary triangle associated with a pair has area $T^2/2$. The finite part is therefore the negative sum of the areas of these triangles; the negative sign comes from the subtraction, not from a negative geometric area.

The same calculation gives a regularized version of the original tropical integral. For $0<\Re s<1$ one has
\[
 \int_0^\infty t^{s-2}\min(t,T)\,dt=\frac{T^s}{s(1-s)}.
\]
Thus the renormalized zeta is
\begin{equation}\label{eq:mellin}
 Z_\Omega^{\rm ren}(s)=\int_0^\infty t^{s-2} L_\Omega^{\rm ren}(t)\,dt
 =\frac{\D_{\Omega,\Gamma}(s)}{s(1-s)},\qquad 2/3<\Re s<1.
\end{equation}
The strip is exact: Tonelli applied to absolute values reduces convergence at $0<\sigma<1$ to the sum of $T^\sigma$, while a single nonzero cut forces divergence for $\sigma\le0$ and the constant positive tail forces divergence for $\sigma\ge1$. Without subtraction, if $K_C>0$, the linear growth requires $\sigma<0$ at infinity, incompatible with small-time convergence. If $K_C=0$, as for parabolas, the quotient integral already has the strip above, even though the integral over the full plane domain diverges. This is an important difference between the two conic examples.

The continuation of \eqref{eq:mellin} to $\Re s>1/3$ follows from \eqref{eq:main}. In this half-plane it has the principal parts
\[
 Z_\Omega^{\rm ren}(s)=-\frac{\D(1)}{s-1}
 +\frac{9r_\Omega/2}{s-2/3}+\frac{4b_\Omega}{s-1/2}+\widetilde H_\Omega(s),
\]
with $\widetilde H_\Omega$ holomorphic. The first two poles are genuine; the third is removable if $b_\Omega=0$. Global continuation follows under the input in Theorem \ref{thm:two}. Notice that the geometric formulas \eqref{eq:perim}--\eqref{eq:area} require no spectral continuation at all, and hold under $C^2$ positive curvature and the periodicity assumptions.

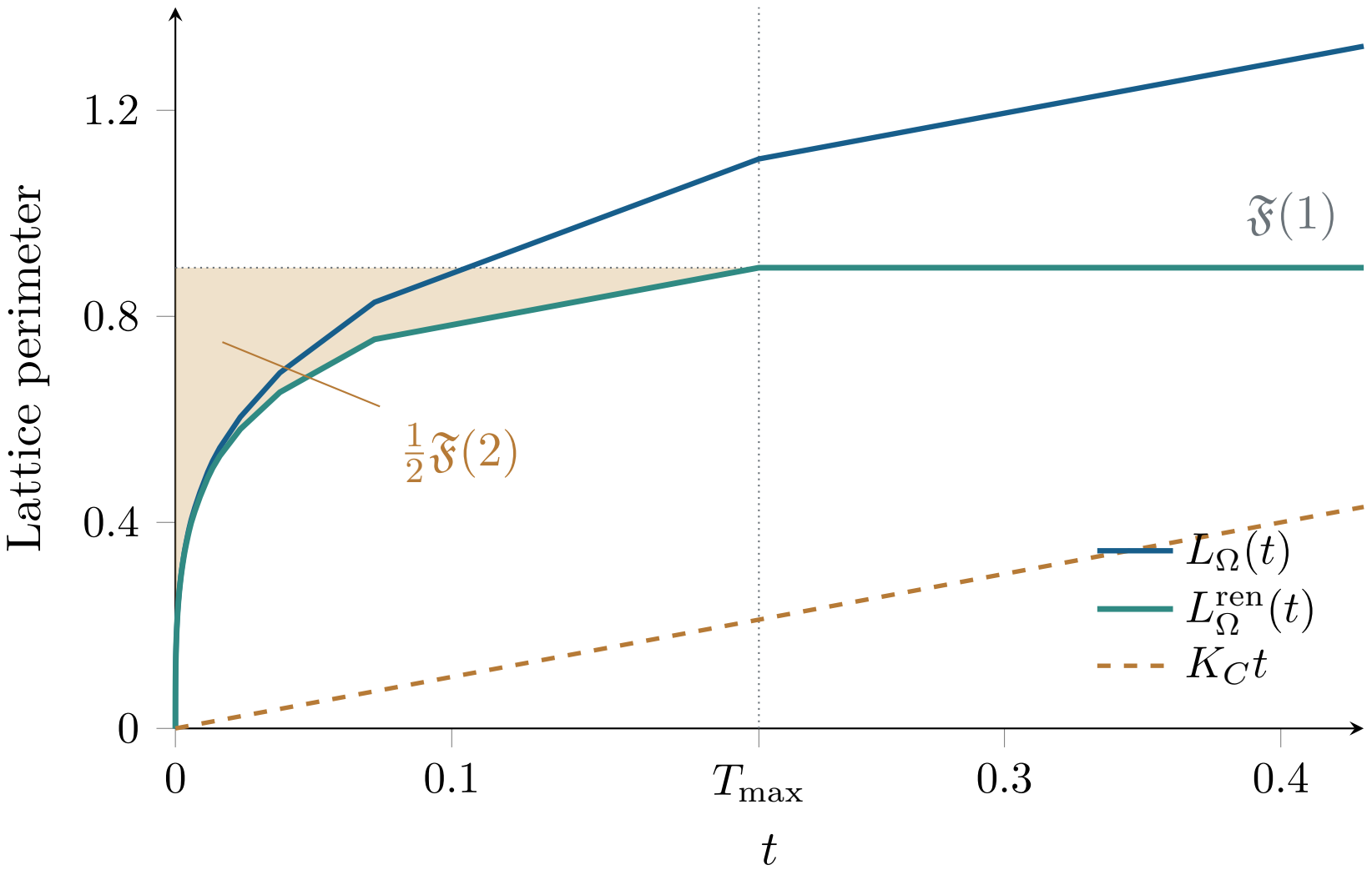
\begin{figure}[htbp]
\centering
\begingroup
\definecolor{GoldenRaw}{HTML}{175E8B}
\definecolor{GoldenRen}{HTML}{308A83}
\definecolor{GoldenCone}{HTML}{B67A36}
\definecolor{GoldenFill}{HTML}{D7B67D}
\definecolor{GoldenGuide}{HTML}{6B7379}
\pgfplotstableread{
t ren raw plateau
0.000000000000 0.000000000000 0.000000000000 0.894427191000
0.000001000000 0.026906221734 0.026907221734 0.894427191000
0.000001050211 0.027338099986 0.027339150197 0.894427191000
0.000001102943 0.027777572558 0.027778675501 0.894427191000
0.000001158323 0.028223557710 0.028224716033 0.894427191000
0.000001216484 0.028674913324 0.028676129808 0.894427191000
0.000001277565 0.029134546518 0.029135824083 0.894427191000
0.000001341713 0.029602866373 0.029604208086 0.894427191000
0.000001409082 0.030078544554 0.030079953636 0.894427191000
0.000001479833 0.030561034140 0.030562513973 0.894427191000
0.000001554137 0.031050886539 0.031052440676 0.894427191000
0.000001632172 0.031548892186 0.031550524358 0.894427191000
0.000001714125 0.032053949165 0.032055663290 0.894427191000
0.000001800193 0.032566114079 0.032567914272 0.894427191000
0.000001890583 0.033086678682 0.033088569265 0.894427191000
0.000001985511 0.033615998115 0.033617983626 0.894427191000
0.000002085206 0.034153639157 0.034155724363 0.894427191000
0.000002189906 0.034698588497 0.034700778404 0.894427191000
0.000002299864 0.035251395896 0.035253695760 0.894427191000
0.000002415343 0.035814916797 0.035817332139 0.894427191000
0.000002536619 0.036389032850 0.036391569469 0.894427191000
0.000002663986 0.036973336593 0.036976000579 0.894427191000
0.000002797747 0.037564579518 0.037567377266 0.894427191000
0.000002938225 0.038163522928 0.038166461153 0.894427191000
0.000003085757 0.038772940227 0.038776025984 0.894427191000
0.000003240696 0.039390908621 0.039394149317 0.894427191000
0.000003403415 0.040018899487 0.040022302902 0.894427191000
0.000003574304 0.040658160526 0.040661734830 0.894427191000
0.000003753774 0.041306159595 0.041309913368 0.894427191000
0.000003942255 0.041966910767 0.041970853021 0.894427191000
0.000004140200 0.042636284332 0.042640424531 0.894427191000
0.000004348083 0.043314986394 0.043319334477 0.894427191000
0.000004566405 0.044005841843 0.044010408249 0.894427191000
0.000004795690 0.044706250873 0.044711046563 0.894427191000
0.000005036486 0.045417643309 0.045422679796 0.894427191000
0.000005289374 0.046138462037 0.046143751411 0.894427191000
0.000005554959 0.046872276484 0.046877831442 0.894427191000
0.000005833879 0.047618679027 0.047624512906 0.894427191000
0.000006126805 0.048377934936 0.048384061741 0.894427191000
0.000006434438 0.049147165335 0.049153599773 0.894427191000
0.000006757518 0.049927878460 0.049934635979 0.894427191000
0.000007096821 0.050719635568 0.050726732389 0.894427191000
0.000007453160 0.051522704626 0.051530157786 0.894427191000
0.000007827391 0.052338257626 0.052346085017 0.894427191000
0.000008220413 0.053168322201 0.053176542613 0.894427191000
0.000008633168 0.054016213135 0.054024846304 0.894427191000
0.000009066649 0.054874885026 0.054883951675 0.894427191000
0.000009521895 0.055742502337 0.055752024233 0.894427191000
0.000010000000 0.056623831131 0.056633831131 0.894427191000
0.000010502111 0.057519577230 0.057530079341 0.894427191000
0.000011029433 0.058432114671 0.058443144104 0.894427191000
0.000011583233 0.059357285281 0.059368868514 0.894427191000
0.000012164839 0.060301027761 0.060313192601 0.894427191000
0.000012775649 0.061253316322 0.061266091972 0.894427191000
0.000013417128 0.062222498028 0.062235915156 0.894427191000
0.000014090817 0.063208365576 0.063222456393 0.894427191000
0.000014798332 0.064202532868 0.064217331200 0.894427191000
0.000015541372 0.065213891847 0.065229433220 0.894427191000
0.000016321721 0.066244137401 0.066260459122 0.894427191000
0.000017141253 0.067290352556 0.067307493808 0.894427191000
0.000018001933 0.068352454660 0.068370456594 0.894427191000
0.000018905830 0.069430768360 0.069449674190 0.894427191000
0.000019855112 0.070528076044 0.070547931156 0.894427191000
0.000020852059 0.071640961656 0.071661813714 0.894427191000
0.000021899063 0.072777808789 0.072799707852 0.894427191000
0.000022998639 0.073932149916 0.073955148555 0.894427191000
0.000024153425 0.075095549507 0.075119702932 0.894427191000
0.000025366195 0.076272043215 0.076297409410 0.894427191000
0.000026639859 0.077459736228 0.077486376086 0.894427191000
0.000027977475 0.078665962376 0.078693939850 0.894427191000
0.000029382254 0.079897652665 0.079927034919 0.894427191000
0.000030857569 0.081151655709 0.081182513278 0.894427191000
0.000032406960 0.082425563606 0.082457970567 0.894427191000
0.000034034149 0.083719916416 0.083753950565 0.894427191000
0.000035743040 0.085032778736 0.085068521776 0.894427191000
0.000037537737 0.086367287962 0.086404825699 0.894427191000
0.000039422547 0.087727199243 0.087766621790 0.894427191000
0.000041401996 0.089101117141 0.089142519137 0.894427191000
0.000043480835 0.090494182308 0.090537663142 0.894427191000
0.000045664054 0.091902319006 0.091947983060 0.894427191000
0.000047956896 0.093348497573 0.093396454469 0.894427191000
0.000050364863 0.094811784867 0.094862149731 0.894427191000
0.000052893737 0.096297473078 0.096350366815 0.894427191000
0.000055549589 0.097796331016 0.097851880605 0.894427191000
0.000058338794 0.099320901805 0.099379240599 0.894427191000
0.000061268048 0.100865502173 0.100926770221 0.894427191000
0.000064344383 0.102453947382 0.102518291764 0.894427191000
0.000067575184 0.104067685437 0.104135260620 0.894427191000
0.000070968206 0.105683261918 0.105754230124 0.894427191000
0.000074531597 0.107325160075 0.107399691672 0.894427191000
0.000078273909 0.108982732422 0.109061006331 0.894427191000
0.000082204126 0.110671813042 0.110754017168 0.894427191000
0.000086331684 0.112386668653 0.112473000337 0.894427191000
0.000090666491 0.114125903454 0.114216569945 0.894427191000
0.000095218954 0.115891278107 0.115986497061 0.894427191000
0.000100000000 0.117690757669 0.117790757669 0.894427191000
0.000101725975 0.118324190397 0.118425916372 0.894427191000
0.000101725975 0.118324190397 0.118425916372 0.894427191000
0.000102107059 0.118463286091 0.118565393150 0.894427191000
0.000102977219 0.118779154280 0.118882131499 0.894427191000
0.000103367192 0.118919934370 0.119023301562 0.894427191000
0.000103434825 0.118944214661 0.119047649486 0.894427191000
0.000104924301 0.119475957666 0.119580881967 0.894427191000
0.000105644404 0.119731594186 0.119837238590 0.894427191000
0.000106379351 0.119991030598 0.120097409950 0.894427191000
0.000107859777 0.120510660211 0.120618519988 0.894427191000
0.000109909922 0.121226160708 0.121336070630 0.894427191000
0.000109909922 0.121226160708 0.121336070630 0.894427191000
0.000110920199 0.121576726632 0.121687646831 0.894427191000
0.000111439277 0.121755808620 0.121867247897 0.894427191000
0.000111439277 0.121755808620 0.121867247897 0.894427191000
0.000111582738 0.121805015632 0.121916598369 0.894427191000
0.000113241027 0.122370492258 0.122483733285 0.894427191000
0.000113452655 0.122442234275 0.122555686930 0.894427191000
0.000114112758 0.122664688860 0.122778801617 0.894427191000
0.000114495687 0.122792970119 0.122907465805 0.894427191000
0.000116475597 0.123452280183 0.123568755780 0.894427191000
0.000116475597 0.123452280183 0.123568755780 0.894427191000
0.000116795917 0.123558306246 0.123675102164 0.894427191000
0.000116795917 0.123558306246 0.123675102164 0.894427191000
0.000117445173 0.123771911480 0.123889356653 0.894427191000
0.000117445173 0.123771911480 0.123889356653 0.894427191000
0.000120925736 0.124910055526 0.125030981262 0.894427191000
0.000121549403 0.125112747261 0.125234296664 0.894427191000
0.000121549403 0.125112747261 0.125234296664 0.894427191000
0.000122802554 0.125517514893 0.125640317447 0.894427191000
0.000123873781 0.125861378966 0.125985252747 0.894427191000
0.000124563360 0.126081354683 0.126205918043 0.894427191000
0.000125089918 0.126248273537 0.126373363456 0.894427191000
0.000125894917 0.126501848154 0.126627743071 0.894427191000
0.000128075903 0.127184496639 0.127312572541 0.894427191000
0.000128367641 0.127275227187 0.127403594827 0.894427191000
0.000128566636 0.127336716826 0.127465283462 0.894427191000
0.000128566636 0.127336716826 0.127465283462 0.894427191000
0.000128841266 0.127421028204 0.127549869470 0.894427191000
0.000131215469 0.128145160045 0.128276375514 0.894427191000
0.000132348916 0.128488594596 0.128620943512 0.894427191000
0.000134647879 0.129180582241 0.129315230120 0.894427191000
0.000136137087 0.129625855466 0.129761992553 0.894427191000
0.000136518341 0.129739087899 0.129875606240 0.894427191000
0.000138614561 0.130357472906 0.130496087467 0.894427191000
0.000140191684 0.130819570006 0.130959761690 0.894427191000
0.000140191684 0.130819570006 0.130959761690 0.894427191000
0.000140887960 0.131022186249 0.131163074209 0.894427191000
0.000141304758 0.131142640732 0.131283945490 0.894427191000
0.000145470800 0.132338295009 0.132483765809 0.894427191000
0.000145470800 0.132338295009 0.132483765809 0.894427191000
0.000147770812 0.132993798273 0.133141569085 0.894427191000
0.000148172129 0.133107371108 0.133255543237 0.894427191000
0.000149556722 0.133496441557 0.133645998279 0.894427191000
0.000150280965 0.133698505386 0.133848786351 0.894427191000
0.000150280965 0.133698505386 0.133848786351 0.894427191000
0.000152333490 0.134267054773 0.134419388262 0.894427191000
0.000154458064 0.134851312745 0.135005770809 0.894427191000
0.000155333742 0.135090372819 0.135245706561 0.894427191000
0.000156104904 0.135299357739 0.135455462643 0.894427191000
0.000159381073 0.136180647272 0.136340028346 0.894427191000
0.000159381073 0.136180647272 0.136340028346 0.894427191000
0.000160645728 0.136518310163 0.136678955891 0.894427191000
0.000160645728 0.136518310163 0.136678955891 0.894427191000
0.000162121904 0.136909496771 0.137071618675 0.894427191000
0.000162121904 0.136909496771 0.137071618675 0.894427191000
0.000164172512 0.137448806700 0.137612979212 0.894427191000
0.000164172512 0.137448806700 0.137612979212 0.894427191000
0.000164639425 0.137570670868 0.137735310293 0.894427191000
0.000166234964 0.137983915512 0.138150150476 0.894427191000
0.000166234964 0.137983915512 0.138150150476 0.894427191000
0.000170441400 0.139064969578 0.139235410978 0.894427191000
0.000172121086 0.139493289628 0.139665410714 0.894427191000
0.000172542243 0.139599842189 0.139772384432 0.894427191000
0.000173182691 0.139760594608 0.139933777299 0.894427191000
0.000173186386 0.139761514690 0.139934701076 0.894427191000
0.000173186386 0.139761514690 0.139934701076 0.894427191000
0.000178325504 0.141030876778 0.141209202282 0.894427191000
0.000178325504 0.141030876778 0.141209202282 0.894427191000
0.000182309192 0.142006880481 0.142189189673 0.894427191000
0.000184871588 0.142629542729 0.142814414318 0.894427191000
0.000186351885 0.142986294172 0.143172646056 0.894427191000
0.000186351885 0.142986294172 0.143172646056 0.894427191000
0.000191784899 0.144284784627 0.144476569527 0.894427191000
0.000195089243 0.145067914135 0.145263003378 0.894427191000
0.000195305475 0.145118728703 0.145314034178 0.894427191000
0.000195532130 0.145171539150 0.145367071280 0.894427191000
0.000195903533 0.145257333396 0.145453236929 0.894427191000
0.000195903533 0.145257333396 0.145453236929 0.894427191000
0.000197706066 0.145670113501 0.145867819568 0.894427191000
0.000199093431 0.145985045198 0.146184138629 0.894427191000
0.000199093431 0.145985045198 0.146184138629 0.894427191000
0.000202637063 0.146782362352 0.146984999414 0.894427191000
0.000204550468 0.147209051744 0.147413602212 0.894427191000
0.000204550468 0.147209051744 0.147413602212 0.894427191000
0.000206678483 0.147679343149 0.147886021633 0.894427191000
0.000206827897 0.147712064788 0.147918892685 0.894427191000
0.000206827897 0.147712064788 0.147918892685 0.894427191000
0.000213747589 0.149213637847 0.149427385435 0.894427191000
0.000215022056 0.149487648269 0.149702670324 0.894427191000
0.000215022056 0.149487648269 0.149702670324 0.894427191000
0.000216147218 0.149727307789 0.149943455007 0.894427191000
0.000216147218 0.149727307789 0.149943455007 0.894427191000
0.000222506592 0.151069135722 0.151291642314 0.894427191000
0.000223713076 0.151321290930 0.151545004006 0.894427191000
0.000229779872 0.152577117619 0.152806897490 0.894427191000
0.000232941963 0.153225346292 0.153458288255 0.894427191000
0.000232941963 0.153225346292 0.153458288255 0.894427191000
0.000242754040 0.155217197945 0.155459951985 0.894427191000
0.000242754040 0.155217197945 0.155459951985 0.894427191000
0.000244247208 0.155517324633 0.155761571840 0.894427191000
0.000245912554 0.155848728566 0.156094641120 0.894427191000
0.000245912554 0.155848728566 0.156094641120 0.894427191000
0.000251744483 0.156997618656 0.157249363139 0.894427191000
0.000252464821 0.157138084491 0.157390549311 0.894427191000
0.000252464821 0.157138084491 0.157390549311 0.894427191000
0.000253199509 0.157279879324 0.157533078833 0.894427191000
0.000255476868 0.157714854848 0.157970331716 0.894427191000
0.000256819933 0.157968694190 0.158225514123 0.894427191000
0.000264334094 0.159373842200 0.159638176294 0.894427191000
0.000267881753 0.160030159155 0.160298040908 0.894427191000
0.000267881753 0.160030159155 0.160298040908 0.894427191000
0.000276219783 0.161556018721 0.161832238504 0.894427191000
0.000285566797 0.163247828110 0.163533394906 0.894427191000
0.000288925700 0.163849071794 0.164137997494 0.894427191000
0.000296362286 0.165165347603 0.165461709889 0.894427191000
0.000298568024 0.165551351611 0.165849919635 0.894427191000
0.000302529105 0.166236618678 0.166539147783 0.894427191000
0.000304252706 0.166531354495 0.166835607201 0.894427191000
0.000304252706 0.166531354495 0.166835607201 0.894427191000
0.000306427764 0.166898939259 0.167205367023 0.894427191000
0.000312349752 0.167887911195 0.168200260947 0.894427191000
0.000317116578 0.168674437612 0.168991554190 0.894427191000
0.000331446910 0.171010281678 0.171341728588 0.894427191000
0.000332785401 0.171225778657 0.171558564057 0.894427191000
0.000334311059 0.171468358403 0.171802669462 0.894427191000
0.000346802399 0.173429498781 0.173776301180 0.894427191000
0.000347917061 0.173602271358 0.173950188419 0.894427191000
0.000349645180 0.173866673525 0.174216318705 0.894427191000
0.000354143438 0.174545910538 0.174900053976 0.894427191000
0.000367819776 0.176583684904 0.176951504680 0.894427191000
0.000367819776 0.176583684904 0.176951504680 0.894427191000
0.000376626859 0.177878326054 0.178254952912 0.894427191000
0.000387449585 0.179447621359 0.179835070945 0.894427191000
0.000393721714 0.180344535844 0.180738257559 0.894427191000
0.000393721714 0.180344535844 0.180738257559 0.894427191000
0.000396050935 0.180672955968 0.181069006903 0.894427191000
0.000398737846 0.181046436553 0.181445174399 0.894427191000
0.000403685749 0.181724299292 0.182127985041 0.894427191000
0.000406998965 0.182171583397 0.182578582361 0.894427191000
0.000408694260 0.182397057630 0.182805751890 0.894427191000
0.000414207671 0.183119314468 0.183533522138 0.894427191000
0.000431735970 0.185380465145 0.185812201115 0.894427191000
0.000431735970 0.185380465145 0.185812201115 0.894427191000
0.000456122853 0.188477599290 0.188933722144 0.894427191000
0.000456122853 0.188477599290 0.188933722144 0.894427191000
0.000456783329 0.188560158704 0.189016942032 0.894427191000
0.000484076130 0.191917173309 0.192401249439 0.894427191000
0.000492283256 0.192910235565 0.193402518821 0.894427191000
0.000501442283 0.194000159734 0.194501602017 0.894427191000
0.000512603049 0.195305969349 0.195818572398 0.894427191000
0.000513891124 0.195454097952 0.195967989075 0.894427191000
0.000513891124 0.195454097952 0.195967989075 0.894427191000
0.000546549063 0.199144445084 0.199690994147 0.894427191000
0.000546549063 0.199144445084 0.199690994147 0.894427191000
0.000564613857 0.201149637229 0.201714251086 0.894427191000
0.000576185347 0.202410929579 0.202987114926 0.894427191000
0.000582423383 0.203078399472 0.203660822855 0.894427191000
0.000582423383 0.203078399472 0.203660822855 0.894427191000
0.000619483936 0.206969757496 0.207589241432 0.894427191000
0.000621950939 0.207223858831 0.207845809770 0.894427191000
0.000649304521 0.209986570647 0.210635875168 0.894427191000
0.000649304521 0.209986570647 0.210635875168 0.894427191000
0.000665645391 0.211604316710 0.212269962100 0.894427191000
0.000667452800 0.211779635460 0.212447088260 0.894427191000
0.000703733953 0.215226344930 0.215930078882 0.894427191000
0.000714114004 0.216191689690 0.216905803693 0.894427191000
0.000768078904 0.221102495606 0.221870574510 0.894427191000
0.000781295259 0.222278751244 0.223060046503 0.894427191000
0.000784777805 0.222581732735 0.223366510540 0.894427191000
0.000828404183 0.226289974868 0.227118379052 0.894427191000
0.000851706269 0.228224047941 0.229075754210 0.894427191000
0.000851706269 0.228224047941 0.229075754210 0.894427191000
0.000889320165 0.231270773518 0.232160093682 0.894427191000
0.000889320165 0.231270773518 0.232160093682 0.894427191000
0.000896130782 0.231808812328 0.232704943110 0.894427191000
0.000896130782 0.231808812328 0.232704943110 0.894427191000
0.000932611465 0.234617824888 0.235550436353 0.894427191000
0.000960723497 0.236726227252 0.237686950749 0.894427191000
0.000960723497 0.236726227252 0.237686950749 0.894427191000
0.000972521802 0.237587503573 0.238560025375 0.894427191000
0.000972521802 0.237587503573 0.238560025375 0.894427191000
0.001026436064 0.241415416127 0.242441852191 0.894427191000
0.001059121975 0.243670744039 0.244729866014 0.894427191000
0.001059121975 0.243670744039 0.244729866014 0.894427191000
0.001069979028 0.244398166584 0.245468145612 0.894427191000
0.001157836589 0.250108908050 0.251266744640 0.894427191000
0.001271037499 0.257240565374 0.258511602873 0.894427191000
0.001271037499 0.257240565374 0.258511602873 0.894427191000
0.001374804344 0.263570342890 0.264945147233 0.894427191000
0.001386261418 0.264246310289 0.265632571707 0.894427191000
0.001386261418 0.264246310289 0.265632571707 0.894427191000
0.001400083902 0.265034191862 0.266434275764 0.894427191000
0.001401707410 0.265123484810 0.266525192220 0.894427191000
0.001553090586 0.273146793123 0.274699883709 0.894427191000
0.001553090586 0.273146793123 0.274699883709 0.894427191000
0.001553639093 0.273174766990 0.274728406083 0.894427191000
0.001553639093 0.273174766990 0.274728406083 0.894427191000
0.001731714837 0.281900478430 0.283632193267 0.894427191000
0.001731714837 0.281900478430 0.283632193267 0.894427191000
0.001942305369 0.291798233424 0.293740538793 0.894427191000
0.001994091234 0.294128597355 0.296122688588 0.894427191000
0.002023309530 0.295384984076 0.297408293605 0.894427191000
0.002193850490 0.302377163452 0.304571013942 0.894427191000
0.002442317641 0.312067382336 0.314509699977 0.894427191000
0.002497722759 0.314117371718 0.316615094477 0.894427191000
0.002869544003 0.327131115238 0.330000659241 0.894427191000
0.002869544003 0.327131115238 0.330000659241 0.894427191000
0.003182343069 0.337453484409 0.340635827478 0.894427191000
0.003331248533 0.342069553812 0.345400802345 0.894427191000
0.003331248533 0.342069553812 0.345400802345 0.894427191000
0.003403531707 0.344165765854 0.347569297561 0.894427191000
0.003914421004 0.357959776883 0.361874197887 0.894427191000
0.003914421004 0.357959776883 0.361874197887 0.894427191000
0.004665898713 0.376746719596 0.381412618309 0.894427191000
0.005028482165 0.385086139000 0.390114621165 0.894427191000
0.005657589051 0.398297383612 0.403954972663 0.894427191000
0.005739839434 0.399860140874 0.405599980308 0.894427191000
0.005739839434 0.399860140874 0.405599980308 0.894427191000
0.007004580325 0.421360736025 0.428365316350 0.894427191000
0.008900700856 0.449802543991 0.458703244847 0.894427191000
0.011693964400 0.486114970067 0.497808934468 0.894427191000
0.013480444357 0.505766249593 0.519246693950 0.894427191000
0.016063402794 0.529012875521 0.545076278315 0.894427191000
0.016063402794 0.529012875521 0.545076278315 0.894427191000
0.023492902593 0.581019374119 0.604512276713 0.894427191000
0.023492902593 0.581019374119 0.604512276713 0.894427191000
0.037811152085 0.652610621579 0.690421773665 0.894427191000
0.072052203838 0.755333776838 0.827385980676 0.894427191000
0.072052203838 0.755333776838 0.827385980676 0.894427191000
0.211145618000 0.894427191000 1.105572809000 0.894427191000
0.211145618000 0.894427191000 1.105572809000 0.894427191000
0.430000000000 0.894427191000 1.324427191000 0.894427191000
}\GoldenData
\begin{tikzpicture}
\begin{axis}[
    width=11cm,height=7.3cm,
    axis lines=left, axis line style={black},
    xmin=0,xmax=0.43,ymin=0,ymax=1.4,
    xlabel={$t$},ylabel={Lattice perimeter},
    xtick={0,0.1,0.211145618,0.3,0.4},
    xticklabels={$0$,$0.1$,$T_{\max}$,$0.3$,$0.4$},
    ytick={0,0.4,0.8,1.2},
    tick align=outside,
    tick label style={font=\small},
    label style={font=\normalsize},
    legend style={at={(0.98,0.035)},anchor=south east,
        draw=none,fill=none,font=\small,cells={anchor=west}},
    legend cell align=left,
    clip=false,
]
\addplot[draw=none,name path=ren,forget plot]
    table[x=t,y=ren]{\GoldenData};
\addplot[draw=none,name path=plateau,forget plot]
    coordinates {(0,0.894427191) (0.211145618,0.894427191)};
\addplot[GoldenFill,fill opacity=0.40,draw=none,forget plot]
    fill between[of=ren and plateau,soft clip={domain=0:0.211145618}];
\addplot[GoldenGuide,densely dotted,thin,forget plot]
    coordinates {(0,0.894427191) (0.43,0.894427191)};
\addplot[GoldenGuide,densely dotted,thin,forget plot]
    coordinates {(0.211145618,0) (0.211145618,1.4)};
\addplot[GoldenRaw,line width=1.2pt,no marks]
    table[x=t,y=raw]{\GoldenData};
\addlegendentry{$L_\Omega(t)$}
\addplot[GoldenRen,line width=1.3pt,no marks]
    table[x=t,y=ren]{\GoldenData};
\addlegendentry{$L_\Omega^{\mathrm{ren}}(t)$}
\addplot[GoldenCone,dashed,line width=1pt,no marks]
    coordinates {(0,0) (0.43,0.43)};
\addlegendentry{$K_Ct$}
\node[anchor=south east,text=GoldenGuide] at
    (axis cs:0.427,0.914) {$\mathfrak F(1)$};
\draw[GoldenCone,thin] (axis cs:0.017,0.75) -- (axis cs:0.074,0.625);
\node[anchor=north west,text=GoldenCone] at
    (axis cs:0.075,0.625) {$\frac12\mathfrak F(2)$};
\end{axis}
\end{tikzpicture}
\endgroup

\caption{Geometric renormalization for the golden hyperbola
$3xy-x^2-y^2=1$ in the positive sector. Subtracting the recession
contribution $K_Ct$ from the lattice perimeter $L_\Omega(t)$ yields
the increasing, concave, piecewise-linear function
$L_\Omega^{\mathrm{ren}}(t)$. After the last branching time
$T_{\max}$ it is constant and equal to $\mathfrak{F}(1)$.
The shaded region between this constant level and the renormalized
perimeter has area $\frac12\mathfrak{F}(2)$.}
\label{fig:geometric-renormalization}
\end{figure}

\section{Examples: periodic hyperbolas}
\subsection{Support functions and the periodic fan.}
A hyperbola is one of the simplest examples of an unbounded convex curve which has a nontrivial linear integral period. It is also an example in which the recession cone carries arithmetic information: its boundary rays are quadratic irrational directions. Let $Q(x,y)=ax^2+bxy+cy^2$ be a primitive integral indefinite binary quadratic form of positive nonsquare discriminant $D=b^2-4ac$. Fix one positive sector $C$ and consider the domain $\Omega_Q=\{z\in C:Q(z)\ge1\}$. The recession cone is the closure of $C$. Write $\D_Q$ for its boundary series with respect to the fundamental branch-preserving stabilizer.

The fundamental positive Pell solution $t^2-Dk^2=4$ (with the parity making the matrix integral) gives
\begin{equation}\label{eq:pell}
 M=\begin{pmatrix}(t-bk)/2&-ck\\ ak&(t+bk)/2\end{pmatrix},\qquad
 \eps=\frac{t+k\sqrt D}{2}>1.
\end{equation}
Direct substitution shows that $M$ preserves $Q$. In real coordinates $Q=XY$ with $X,Y>0$ on the chosen sector, the change of coordinates has determinant of absolute value $\sqrt D$, and one can order the coordinates so that $M(X,Y)=(\eps X,\eps^{-1}Y)$. The parametrization $(e^\theta,e^{-\theta})$ therefore has period $P=\log\eps$ in the quotient. The dual transformation is $B=M^{-T}$. Because the asymptotes are irrational, every nonzero lattice vector of the closed dual cone is interior.

For a normal $u=(p,q)$ define
\[
 g(u)=-cp^2+bpq-aq^2,\qquad q_0(u)=4g(u)/D,\qquad \Delta=\operatorname{disc}(q_0)=16/D.
\]
Then
\begin{equation}\label{eq:hypheight}
 h(u)=\sqrt{q_0(u)}=2\sqrt{g(u)/D}.
\end{equation}
Indeed in product coordinates the functional is $\alpha X+\beta Y$, whose minimum on $XY\ge1$ is $2\sqrt{\alpha\beta}$. The inverse matrix of $Q$ gives $4\alpha\beta=4g(u)/D$. The support is strictly superadditive on independent normals, and $B$-invariant. If $b_0$ is the symmetric polarization of $q_0$, then
\[
 b_0(u,v)^2-q_0(u)q_0(v)=\frac{\Delta}{4}\det(u,v)^2.
\]
There is a useful elementary relation among three support heights. Write $a_0=h(u)$, $b_1=h(v)$ and $T=h(u+v)-a_0-b_1$ for a unimodular pair. The preceding identity factors as
\begin{equation}\label{eq:quartic}
 T(T+2a_0)(T+2b_1)(T+2a_0+2b_1)=\Delta.
\end{equation}
In particular $T<\Delta^{1/4}$. Replacing either parent by the mediant increases its height, so the new time decreases. This is another way of seeing the branching monotonicity in this example. In a unimodular chart write $F(x)=h(x,1)$. Differentiating its squared quadratic expression gives
\begin{equation}\label{eq:hypcurv}
 F''(x)=-\frac{\Delta}{4F(x)^3},\qquad
 \kappa(u)=\frac{2}{Dh(u)^3}=\frac{\sqrt D}{4}g(u)^{-3/2}.
\end{equation}
Thus the Hata integral here has the particularly transparent form $T_I=4/[D(b+d)]\int_I S_I(x)F(x)^{-3}dx$ (the letters $b,d$ in this formula are Farey denominators). Arithmetic enters through the inverse cube of a quadratic support height.

\subsection{The first two poles and the first Eisenstein strip.}
Suppose that $D$ is fundamental, and let $K=\Q(\sqrt D)$. There is a narrow ideal class $\mathfrak c$ associated with the positive dual sector of $g$. To specify it, choose a unimodular basis whose first vector lies in that sector, and write $g(p,q)=A'p^2+B'pq+C'q^2$, with $A'>0$. The ideal $\mathfrak a=A'\Z+\frac{B'+\sqrt D}{2}\Z$ of $\mathcal O_K$ has norm $A'$, and $\mathfrak c=[\mathfrak a]^{-1}$ in the narrow class group, choosing the embedding signs so that the chosen sector corresponds to totally positive elements. Put
\[
 \omega(s)=\sum_{m,n\ge1}[mn(m+n)]^{-s},
\]
the unnormalized Witten zeta of $\mathrm{SU}(3)$ (equivalently the diagonal Mordell--Tornheim series). The following result describes the boundary series rather explicitly in the first two strips.

\begin{theorem}[First poles and first-strip factorization]\label{thm:hypfirst}
Let $Q$ be as above, of fundamental discriminant $D$, and use its fundamental branch-preserving period. Then
\begin{equation}\label{eq:hypdecomp}
 \D_Q(s)=\frac{r_Q}{s-2/3}+\frac{b_Q}{s-1/2}+\mathcal R_Q(s),
\end{equation}
where
\begin{equation}\label{eq:hypres}
 r_Q=C_{\rm aff}L_{\rm aff},\qquad
 b_Q=\frac{D^{1/4}}{2\zeta(3/2)}\zeta_K(3/4,\mathfrak c),\qquad
 L_{\rm aff}=\Laff(\partial\Omega_Q/\Gamma).
\end{equation}
The remainder $\mathcal R_Q$ is holomorphic for $\Re s>1/3$. Moreover, subject to the uniform spectral continuation of Theorem \ref{thm:two} and the first continuous-spectrum correction specified below, in $0<\Re s<1/3$,
\begin{equation}\label{eq:firststrip}
 \mathcal R_Q(s)=\left(\frac{\sqrt D}{4}\right)^s
 \frac{\zeta_K(3s/2,\mathfrak c)\omega(s)}{\zeta(3s-1)\zeta(3s)}+H_Q(s),
\end{equation}
where $H_Q$ is holomorphic in that strip.
\end{theorem}
There are two kinds of arithmetic in the formula. A normal in the chosen sector corresponds to a totally positive element of $\mathfrak a$, and, modulo totally positive units, to an integral ideal of norm $g(u)$ in $\mathfrak c$. Removing nonprimitive normals divides the ideal sum by $\zeta(3s)$, by homogeneity. In particular the primitive height series is
\begin{equation}\label{eq:heightzeta}
 A_Q(z)=\sum_{[u]\prim}h(u)^{-z}=\left(\frac{\sqrt D}{2}\right)^z\frac{\zeta_K(z/2,\mathfrak c)}{\zeta(z)},
\end{equation}
and \eqref{eq:hypcurv} gives $\Cur_{\Omega_Q,\Gamma}(s)=(\sqrt D/4)^s\zeta_K(3s/2,\mathfrak c)/\zeta(3s)$. Theorem \ref{thm:one} now gives the first assertion. Since the product-coordinate parametrization $(e^\theta,e^{-\theta})$ has determinant of its first two derivatives of absolute value two, $L_{\rm aff}=2^{1/3}D^{-1/6}\log\eps$. The first residue therefore measures the logarithm of a unit, whereas the second samples an interior value of a partial Dedekind zeta. The decomposition also reads $\D_Q=[2\zeta(2s)+C_0]\Cur_{\Omega_Q,\Gamma}+\widetilde H_Q$, with $\widetilde H_Q$ holomorphic for $\Re s>1/3$.

The factor $\omega$ is of a different origin: it is the universal denominator sum $[bd(b+d)]^{-s}$ of Farey interpolation. The proposed first continuous-spectrum correction says that, on the two-torus, the modular-inverse distribution $\mathcal K(w)=\sum_{b\ge1}b^{-2w}\sum_{a\bmod b}^{*}\delta_{(a/b,\bar a/b)}$ differs from $\mathcal E(w)\otimes\mathcal E(w)/[\zeta(2w-1)\zeta(2w)]$ by a holomorphic distribution in $0<\Re w<1/2$, where $\mathcal E(w)=\sum_{b\ge1}b^{-2w}\sum_{a\bmod b}\delta_{a/b}$. Its two factors give the ideal sum and the universal Farey sum at $w=3s/2$. This correction requires verification, in particular for the nonzero spectral modes. The detailed argument is reserved for the companion \cite{Companion}. In this strip the factorization would restrict possible poles to $s=\rho/3$, for nontrivial zeros $\rho$ of $\zeta$; at a simple zero the candidate residue is
\[
 \left(\frac{\sqrt D}{4}\right)^{\rho/3}
 \frac{\zeta_K(\rho/2,\mathfrak c)\omega(\rho/3)}{3\zeta'(\rho)\zeta(\rho-1)}.
\]
The Riemann hypothesis would place these possible poles on the line $\Re s=1/6$. A converse requires a noncancellation assertion which is not implicit in the formula.

\subsection{A picture of the poles in the whole plane.}
One can ask for a more complete picture of the singularities. In addition to the two distinguished poles, successive terms of the curvature expansion introduce shifted spectral parameters. The following table records the resulting proposed containment of the pole set. It is important that it is a containment, rather than a claim that every listed point is a pole.

\begin{theorem}[Candidate global pole profile, conditional on the spectral input]\label{thm:hyppoles}
Under the hypotheses of Theorem \ref{thm:hypfirst}, assume the uniform continuation, first-strip correction, same-sign/opposite-sign residue comparisons, and common pole-order bounds of the spectral argument in \cite{Companion}. Let $1/4+\tau_\nu^2$ be a cuspidal Laplace eigenvalue of the full modular group, with parity $\epsilon_\nu=\pm1$ under $z\mapsto-\bar z$, and let $j\ge0$ be integral. The proposed possible pole locations are as follows:
\begin{center}
\small
\begin{tabular}{@{}lll@{}}
\toprule
Origin & Possible locations & Condition\\
\midrule
Curvature & $2/3$ & genuine simple pole\\
Fixed-normal paths & $1/2-j$ & at most simple$^*$\\
Even cuspidal & $1/3-4j/3\pm2i\tau_\nu/3$ & $\epsilon_\nu=1$\\
Odd cuspidal & $-1/3-4j/3\pm2i\tau_\nu/3$ & $\epsilon_\nu=-1$\\
Eisenstein & $\rho/3-4j/3$ & $\zeta(\rho)=0$, nontrivial\\
Residual real & $-j/3$ & possible only\\
\bottomrule
\end{tabular}
\end{center}
\noindent $^*$For the higher half-integers the asserted simplicity also uses regularity of the other spectral terms there. The possible residue at $1/2$ is given unconditionally by \eqref{eq:hypres}.
\end{theorem}
The parity restriction comes from adding the two orientations of a Farey pair. At Taylor order $j$ changing the determinant sign contributes $(-1)^j$; the proposed comparison of spectral residues at $w=1/2-r+i\tau_\nu$ adds $(-1)^r\epsilon_\nu$. The surviving terms are those for which $1+(-1)^{j+r}\epsilon_\nu$ is nonzero. The analogous Eisenstein multiplier is $1+(-1)^{j+r}$. Since $w=3s/2+j$, this gives the spacings in the table. These spectral sign comparisons and uniform bounds, rather than the geometric expansion, are the unverified part of the proposed proof; the full treatment is deferred to \cite{Companion}.

\begin{figure}[htbp]
    \centering
    \includegraphics[width=\textwidth]{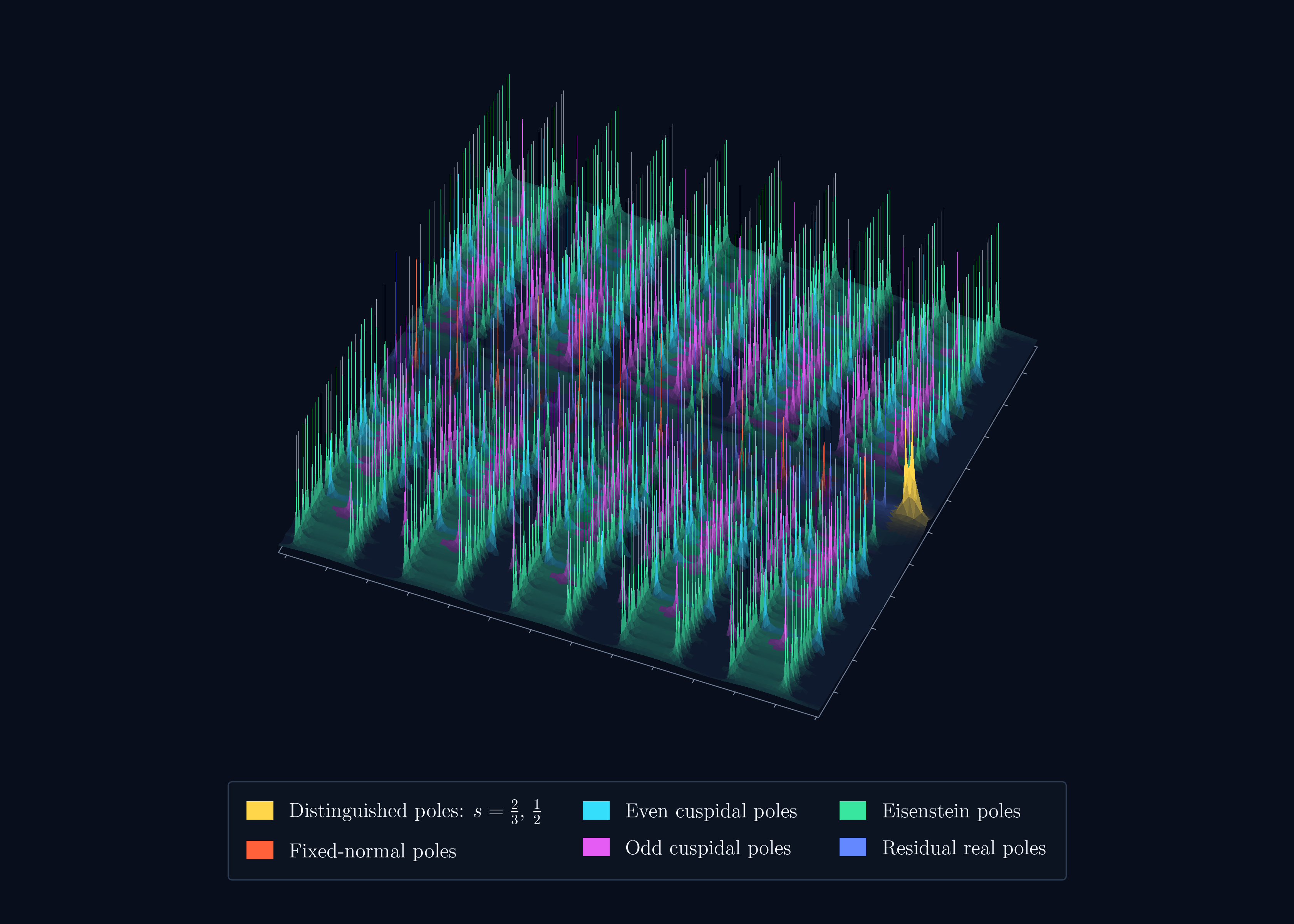}
    \caption{
        The spectral landscape of the boundary zeta function
        of the golden hyperbola. The two distinguished poles,
        $s=2/3$ and $s=1/2$, are shown in gold.
        The remaining colors distinguish the fixed-normal,
        even cuspidal, odd cuspidal, Eisenstein, and residual
        real families. The locations are computed from the
        spectral parameters, while the unknown residues
        are illustrative.
    }
    \label{fig:golden-spectral-landscape}
\end{figure}

The half-integer row has a more elementary geometric interpretation. Follow the neighbors $v_n=v_0+nu$ of a fixed normal $u$, set $a=h(u)$ and $d^2=\Delta/(4a^4)$, and center the parameter at $x=n+b_0(u,v_0)/a^2+1/2$. The time along this branch is
\[
 T_u(x)=a\left(\sqrt{(x+1/2)^2-d^2}-\sqrt{(x-1/2)^2-d^2}-1\right).
\]
Only even inverse powers occur after the leading $x^{-2}$ term. Define the coefficients by the asymptotic expansion
\[
 T_u(x)^s\sim\left(\frac{\Delta}{8a^3}\right)^s\sum_{j\ge0}P_j(s,d^2)x^{-2s-2j},\qquad
 P_j(s,X)=\sum_{l=0}^jp_{j,l}(s)X^l,
\]
with $P_0=1$, $P_1=s(1+3X)/4$. Summation along the two branches via Hurwitz zeta explains the half-integers $s_j=1/2-j$. Subject to the uniform spectral regularity at the corresponding odd quarter-integers, their candidate residues are
\begin{equation}\label{eq:higherres}
 b_{Q,j}=\left(\frac{\Delta}{8}\right)^{s_j}
 \sum_{l=0}^jp_{j,l}(s_j)\left(\frac{\Delta}{4}\right)^l A_Q(3s_j+4l).
\end{equation}
At $j=0$ this is $b_Q$; at $j=1$ it is $-\frac18\sqrt{D/2}\,[A_Q(-3/2)+\frac{12}{D}A_Q(5/2)]$. The continued height series here must not be replaced by a divergent sum. The derivation is deferred to \cite{Companion}.

For a concrete example take $Q=x^2+xy-y^2$, with $D=5$. The narrow class number is one, and hence the universal decomposition takes the particularly simple form
\[
 \D_Q(s)=\left(\frac{\sqrt5}{4}\right)^s
 \frac{\zeta(3s/2)L(3s/2,\chi_5)}{\zeta(3s)}[2\zeta(2s)+C_0]+\widetilde H_Q(s).
\]
In this case $b_Q<0$: $\zeta(3/4)<0$ and $L(w,\chi_5)>0$ for real $w>0$, as one sees by grouping the latter sum in blocks of five and using the strict convexity of $x^{-w}$. There are exactly two simple poles in $\Re s>1/3$ independently of the refined spectral claims.

\subsection{The values at one and two.}
There is rather different information in the two ordinary convergent values $\D_Q(1)$ and $\D_Q(2)$. Let $w_i$ be the caustic conormals in one period, with $w_{i-1}+w_{i+1}=c_iw_i$, and write $a_i=g(w_i)>0$, $h_i=2\sqrt{a_i/D}$ and $I_Q=\{i\bmod\ell:c_i>2\}$. Let
\[
 \alpha_Q=\sum_i h_i(c_i h_i-h_{i-1}-h_{i+1})
 =\frac4D\left(\sum_i c_i a_i-2\sum_i\sqrt{a_i a_{i+1}}\right).
\]
The first special value is algebraic; the second is not, but it recovers a unit after an algebraic correction.

\begin{theorem}[Special values]\label{thm:hypspecial}
For a primitive indefinite integral form of nonsquare positive discriminant $D$, with fundamental branch-preserving unit $\eps>1$ and $K=\Q(\sqrt D)$, the boundary zeta satisfies
\begin{equation}\label{eq:val1}
 \begin{aligned}
 \D_Q(1)&=\frac2{\sqrt D}\sum_{i\in I_Q}(c_i-2)\sqrt{a_i},\\
 K(\D_Q(1))&=K(\sqrt{a_i}:i\in I_Q).
 \end{aligned}
\end{equation}
Moreover,
\begin{equation}\label{eq:val2}
 \D_Q(2)=\frac{2\log\eps}{\sqrt D}-\alpha_Q,
 \qquad \eps=\exp\left(\frac{\sqrt D}{2}(\D_Q(2)+\alpha_Q)\right).
\end{equation}
In particular the first value generates a totally real multiquadratic extension of $K$, and the second value is transcendental. For nonfundamental $D$, the unit is taken in the corresponding quadratic order.
\end{theorem}
The explanation is geometric. The value at one is the constant part of the lattice perimeter after the last branching time (\eqref{eq:perim}); for a hyperbola the supporting heights are square roots of represented integers. Positive coefficients prevent cancellation within any square class, and the distinct square classes are separate Galois character spaces. The value at two is twice the area of the region between the caustic tangent polygon and the hyperbola. Radial sectors to the polygon have total area $\alpha_Q/2$, while radial sectors to the hyperbola have area $\log\eps/\sqrt D$: in coordinates $X=\sqrt q e^\theta$, $Y=\sqrt q e^{-\theta}$ the area element is $dq\,d\theta/\sqrt D$. This accounts for both the algebraic correction and the appearance of the logarithm. Hermite--Lindemann gives transcendence. The details are reserved for \cite{Companion}. These observations suggest a connection with Hilbert's twelfth problem, rather than a solution of it.

For example, take $Q=3xy-x^2-y^2$, of discriminant five. The caustic conormal sequence has one point per period, which may be represented by $(1,0)$; here $a_0=1,c_0=3$. Thus
\[
 \D_Q(1)=\frac2{\sqrt5},\qquad
 \D_Q(2)=\frac2{\sqrt5}\log\frac{3+\sqrt5}{2}-\frac45.
\]

\section{Parabolas}
The parabolic case is different in a rather nice way: the coefficient of curvature in the Farey formula is constant, and so there is no need to settle for a decomposition up to a remainder. The period is affine, not linear. Let $\Omega_a=\{(x,y):y\ge ax^2\}$ with $a>0$, and set $k=1/(4a)$. The primitive orientation-preserving integral-affine symmetry is
\[
 M_a(x,y)=(x+2k,y+x+k).
\]
The graph is invariant, as follows by expanding $a(x+2k)^2$. The $m$th power is $(x+2km,y+mx+km^2)$ and the induced action on normals is $(p,b)\mapsto(p-mb,b)$. Here $b>0$ is exactly the set of nonzero finite support directions in the interior dual cone. The horizontal components of the affine shift are allowed to be real, as explained in \S2.Minimization of $pX+baX^2$ gives $h(p,b)=-kp^2/b$. For $u=(p,b),v=(q,d)$ we obtain
\[
 T(u,v)=k\left(\frac{p^2}{b}+\frac{q^2}{d}-\frac{(p+q)^2}{b+d}\right)
 =\frac{k(pd-qb)^2}{bd(b+d)}.
\]
Choose the orientation $pd-qb=1$. If $b,d>0$ are coprime, every solution $(p,q)$ is of the form $(p_0+nb,q_0+nd)$, so these solutions make exactly one orbit under the primitive shear. Conversely the determinant condition implies coprimality. Under a period of index $m$ the orbit splits into $m$ orbits. Thus the boundary zeta is exactly
\begin{equation}\label{eq:para}
 \D_{a,m}(s)=mk^s\sum_{\substack{b,d\ge1\\(b,d)=1}}[bd(b+d)]^{-s}
 =mk^s\frac{\omega(s)}{\zeta(3s)},\qquad \Re s>2/3.
\end{equation}
The last equality is just separation of the common divisor in the unrestricted sum: all three factors scale by it. The unnormalized Witten zeta $\omega$ has global meromorphic continuation by Romik \cite{Romik}, so this example has unconditional global continuation, independently of the general spectral argument. The convergence abscissa is $2/3$ by the elementary denominator estimate in \S2. A slightly more general setting is useful. If a periodic Farey forest is given by finitely many quadratic support profiles with $-f_i''/2=k_i>0$ on their normalized sectors, and each sector has the same primitive-denominator parametrization just used, put $S_L(s)=\sum_{i=1}^r k_i^s$. The corresponding formula is $\D_L(s)=S_L(s)\omega(s)/\zeta(3s)$. The qualification about parametrization is important: merely having a quadratic profile on a finite interval between arbitrary normals does not establish this counting identity. For the single parabola the hypothesis holds with $r=m$ identical weights.

For comparison with the general formula, $f(x)=-kx^2$, and so $\kappa(p,b)=k/b^3$. Under the shear of index $m$ the primitive numerators modulo $mb$ number $m\varphi(b)$. It follows directly that
\[
 \Cur_{a,m}(s)=mk^s\frac{\zeta(3s-1)}{\zeta(3s)}.
\]
The equiaffine length in a period is $m(2a)^{-2/3}$: the horizontal shift is $m/(2a)$, and $|\det(\gamma',\gamma'')|=2a$ for $\gamma(X)=(X,aX^2)$. The two distinguished residues are therefore
\[
 r_{a,m}=C_{\rm aff}m(2a)^{-2/3},\qquad
 b_{a,m}=\frac{m\zeta(1/2)}{2\sqrt a\,\zeta(3/2)}<0.
\]
The parabola always has both poles. Formula \eqref{eq:main} takes the expected form with the displayed curvature series; its remainder is globally meromorphic in this example by \eqref{eq:para} and holomorphic in $\Re s>1/3$.

Unlike the hyperbola, the parabola has $K_C=0$. Its caustic conormal sequence is a row with $c_i=2$ for every $i$. We can even visualize the wavefront far from the boundary: once $t\ge k/2$, the maximal time, the only necessary supports are those with $b=1$, and the same piecewise linear graph is translated upward with speed one. Consequently its lattice perimeter is constant. The classical values $\omega(1)=2\zeta(3)$ and $\omega(2)=\zeta(6)/3$ give
\[
 \D_{a,m}(1)=2mk,\qquad \D_{a,m}(2)=mk^2/3.
\]
In the weighted model the corresponding values are $2S_L(1)$ and $S_L(2)/3$. Whenever the perimeter identity \eqref{eq:perim} holds for that model, it gives $Z_L^{\rm ren}(s)=\omega(s)S_L(s)/(s(1-s)\zeta(3s))$ and, beyond the last cut,
\[
 A_L(R)=\frac{K_C}{2}R^2+2S_L(1)R-\frac16 S_L(2).
\]
In particular for a parabola $A_{a,m}(R)=2mkR-mk^2/6$ for $R\ge k/2$. Its finite part equals the continued value $Z^{\rm ren}_{a,m}(2)=-mk^2/6$. The exact quotient in \eqref{eq:para} also gives much more information about poles than we have for a general hyperbola. Romik's result gives simple poles of $\omega$ at $2/3$ and $1/2-j$ ($j\ge0$), with nonzero residues, together with $\omega(0)=1/3$ and $\omega(-n)=0$ for positive integers $n$. Since $\zeta(3s)$ is finite and nonzero at those half-integers and at $2/3$, the same poles are genuine for $\D_{a,m}$. The other candidates are $s=\rho/3$, for nontrivial zeros of $\zeta$, and $s=-2n/3$ ($n\ge1$, $3\nmid n$). The latter are at most simple. The trivial zeros at negative even integers in $s$ are canceled by the zeros of $\omega$. At a nontrivial zero, actual pole order depends on cancellation. There is no need to add any cuspidal family. For the weighted model the residues at the two distinguished poles are
\[
 r_L=\frac{\sqrt3\Gamma(1/3)^3}{\pi^3}S_L(2/3),\qquad
 b_L=\frac{\zeta(1/2)}{\zeta(3/2)}S_L(1/2).
\]
Its renormalized area zeta has in addition genuine simple poles at zero and one, since $\D_L(0)=-2r/3$ and $\D_L(1)=2S_L(1)$. In particular
\[
 Z_L^{\rm ren}(s)=-\frac{2S_L(1)}{s-1}+\frac{9r_L/2}{s-2/3}
 +\frac{4b_L}{s-1/2}-\frac{2r}{3s}+R_L(s),
\]
where $R_L$ is meromorphic and regular at the four extracted points. Under RH its nonreal poles lie on $\Re s=1/6$; a converse again needs noncancellation. It is rather striking that the elementary symmetry of a parabola has led to an exact quotient of two classical zeta functions.

\section{Conclusion}

One of the interesting features of the boundary zeta function is that it brings together two rather different aspects of the geometry of a convex curve. Its first pole measures the equiaffine length of the curve, while its second pole involves the distribution of curvature along rational directions. It is somewhat surprising that a series constructed entirely from rational supporting lines should recover a classical invariant of affine differential geometry. In this respect, the boundary zeta function provides a way of passing from the discrete geometry of the integer lattice to the continuous geometry of the curve. There is also a rather satisfactory geometric interpretation of the function in terms of the tropical wavefront. Although the ordinary tropical zeta integral diverges for the periodic domains considered here, much of this divergence comes from the geometry of the recession cone. By subtracting its contribution, we obtain a function which retains information about the original curve. The values at \(s=1\) and \(s=2\) have particularly simple geometric interpretations: the first measures the eventual difference between the perimeters of the two wavefronts, while the second determines the finite part of the area swept out by the wavefront. It would be interesting to know whether other special values have equally natural geometric interpretations. The relation between the regularity of a convex curve and the analytic behavior of its boundary zeta function deserves further investigation. Infinite differentiability makes it possible to carry the local curvature expansion to arbitrarily high order. Under the analytic hypotheses of Theorem \ref{thm:two}, this gives meromorphic continuation to the entire complex plane. The example of a finitely differentiable curve suggests, however, that smoothness is not the whole story. The way in which the nonsmooth points are situated with respect to the tropical caustic also plays a role. One might hope to find a geometric condition for meromorphic continuation which is weaker than infinite differentiability and which takes this additional information into account. Hyperbolas and parabolas exhibit a particularly nice contrast. For a parabola, the arithmetic part of the problem is essentially independent of the particular point of the curve under consideration, and the boundary zeta function can be expressed exactly in terms of classical zeta functions. For a hyperbola, the situation is considerably richer. The distribution of rational tangents is governed by the arithmetic of a real quadratic field, and this arithmetic enters both into the proposed description of the poles and into the special values of the function. It is curious that two curves which are so closely related from the standpoint of classical affine geometry should give rise to rather different analytic functions when the integer lattice is taken into consideration. Perhaps the most intriguing arithmetic question concerns the special values of the boundary zeta functions of hyperbolas. The appearance of algebraic extensions of real quadratic fields, and the possibility of recovering a fundamental unit from geometric quantities, suggest that there may be more to this construction than a method of evaluating certain series. It would be interesting to understand whether suitable combinations of special values give rise to abelian extensions of real quadratic fields, and whether this construction has some bearing on Hilbert's twelfth problem. At present, the examples give some encouragement to this point of view, although a general arithmetic theory remains to be developed.There is another question which is perhaps more geometric in nature. To what extent does the boundary zeta function determine the convex curve from which it arises? Certainly, two domains which are equivalent under an integral-affine transformation have the same boundary zeta function. The converse is much less apparent. A good place to begin would be with periodic hyperbolas of a fixed discriminant. Can one distinguish inequivalent classes of quadratic forms by their boundary zeta functions? More generally, can one construct two periodic convex curves which are not integral-affinely equivalent but have identical branching spectra? Finally, there seems to be no compelling reason to restrict this investigation to dimension two. In higher dimensions, one can still move rational supporting hyperplanes inward and study the singularities of the resulting tropical wavefront. The combinatorics of the caustic will undoubtedly be more complicated, and there is no immediate substitute for the particularly simple subdivision of a planar rational cone into unimodular cones. Nevertheless, the residue formula in dimension two suggests that analogous constructions might recover higher-dimensional affine invariants.We have seen several indications that the tropical caustic is a useful means of studying the interaction between convex geometry and arithmetic. It would be worthwhile to understand more systematically which properties of a convex domain are visible in its caustic, and which of these properties can be recovered from the associated zeta function alone.

\section{Acknowledgments}

I would like to thank Mikhail Shkolnikov for the invaluable discussions we have had regarding the tropical optics of hyperbolas and, above all, for the questions he posed to me, which were crucial to this note. In particular, I am grateful for his comment on the possibility of relating Hilbert’s 12th problem to the special values of the boundary zeta function of hyperbolas; that problem was the inspiration for this paper. I would also like to thank Ernesto Lupercio for his suggestions on how to improve the presentation of this article, as well as for suggesting and including the geometric renormalization discussed in Section $3$. I would also like to thank the Mathematics Department at CINVESTAV-IPN and ICMS-Sofia at the Institute of Mathematics and Informatics of the Bulgarian Academy of Sciences, where part of this work was carried out.

\subsection*{Use of generative AI tools}
The mathematical ideas and proof strategies are the autor own. The autor used ChatGPT (OpenAI) and Gemini (Google) to assist with checking arguments and references , numerical calculations , latex coding and carring out experimentation. The autor take responsibility of the manuscript.

\end{document}